\documentclass[11pt]{amsart}

\usepackage[a4paper,margin=2.5cm]{geometry}
\usepackage{amsmath,amssymb,amsfonts,amsthm,amscd,amsxtra,mathtools}
\usepackage{mathrsfs}
\IfFileExists{bbm.sty}{\usepackage{bbm}}{}
\providecommand{\mathbbm}[1]{\mathbf{#1}}
\usepackage{graphicx}
\usepackage{xcolor}
\usepackage{float}
\usepackage{enumitem}
\usepackage{microtype}
\usepackage{verbatim}
\usepackage{booktabs}
\usepackage{tabularx}
\usepackage{array}
\usepackage{tikz}
\usetikzlibrary{patterns,arrows.meta,decorations.pathreplacing}
\usetikzlibrary{fit}
\usepackage[colorlinks=true,linkcolor=blue,citecolor=blue,urlcolor=blue]{hyperref}
\allowdisplaybreaks
\setlist{nosep,leftmargin=2.2em}
\numberwithin{equation}{section}

\newcommand{\R}{\mathbb R}
\newcommand{\Z}{\mathbb Z}
\newcommand{\N}{\mathbb N}
\newcommand{\T}{\mathbb T}
\newcommand{\C}{\mathbb C}
\newcommand{\E}{\mathbb E}
\renewcommand{\P}{\mathbb P}
\newcommand{\ind}{\mathbbm{1}}

\newcommand{\im}{\operatorname{Im}}
\newcommand{\rea}{\operatorname{Re}}

\newcommand{\id}{\operatorname{id}}

\theoremstyle{plain}
\newtheorem{thm}{Theorem}[section]
\newtheorem{proposition}[thm]{Proposition}
\newtheorem{lemma}[thm]{Lemma}
\newtheorem{corollary}[thm]{Corollary}

\theoremstyle{definition}
\newtheorem{definition}[thm]{Definition}
\newtheorem{assumption}[thm]{Assumption}

\theoremstyle{remark}
\newtheorem{remark}[thm]{Remark}

\title{Rates of convergence for localized disturbance flows and Hastings--Levitov$(0)$}

\author{Yuxuan Zong$^1$}
\address[Yuxuan Zong]{School of Mathematical Sciences, Peking University, Beijing, China}

\email{yxzong25@stu.pku.edu.cn}
\thanks{$^1$School of Mathematical Sciences, Peking University, Beijing, China}

\hypersetup{pdftitle={Rates of convergence for localized disturbance flows and Hastings-Levitov(0)},pdfauthor={Yuxuan Zong}}
\begin{document}

\begin{abstract}
Localized disturbance flows~\cite{NT15} are defined by composing order-preserving maps that are small, localized perturbations of the identity. In~\cite{CLPZ26}, a criterion for their path-Hausdorff convergence to the Brownian web and the cylindrical Brownian web was established and applied to Hastings--Levitov$(0)$ aggregation. We establish power-law convergence rates to coalescing Brownian flows at each fixed time in expected generalized L\'evy distance. Then we apply these approaches to the radial, stationary, and cylindrical Hastings--Levitov$(0)$ aggregation models, obtaining power-law convergence rates for their harmonic measure flows, and further establish a joint strong approximation of any fixed finite collection of fingers by backward coalescing Brownian motions at a power-law rate.
\end{abstract}

\maketitle
\tableofcontents

\section{Introduction and main results}\label{S.introduction}

Coalescing Brownian motions on $\R$, introduced by Arratia~\cite{Arr79}, can be represented by nondecreasing random maps that are almost surely step functions for fixed $s<t$. Paths started from any finite set of points at time $s$ evolve independently as Brownian motions until they meet and then move together. Let $\Phi_{s,t}(x)$ denote the position at time $t>s$ of the path started at $x$ at time $s$. Arratia showed that these positions form a locally finite set $\{y_i\}_{i\in\Z}$ almost surely. For the right-continuous version, the starting points reaching $y_i$ form an interval $[a_i,a_{i+1})$, so $\Phi_{s,t}(x)=y_i$ for $x\in[a_i,a_{i+1})$. The generalized inverse of $\Phi_{s,t}$ has the law of the backward coalescing Brownian map from $t$ to $s$.

Convergence to coalescing Brownian flows or to the Brownian web~\cite{TW98,FINR04,CMT19} has been established for various discrete and continuous stochastic models~\cite{Pit98,CFD09,Nis11,BGS15}; see~\cite{SSS17} for further results. The above order-preserving structure appears in localized disturbance flows, constructed by composing nondecreasing perturbations of the identity at random locations. Norris and Turner~\cite{NT15} proved that, as the disturbances become small and spatially localized, the rescaled flows converge to the coalescing Brownian flow on the circle in the weak-flow topology, with a corresponding local limit on the line. Chen, Li, Procaccia, and Zong~\cite{CLPZ26} provided a criterion for path-Hausdorff convergence of localized disturbance flows to the Brownian web on the line or the cylindrical Brownian web on the circle.

The harmonic measure flow of the Hastings--Levitov$(0)$ (HL$(0)$) aggregation model, introduced by Hastings and Levitov~\cite{HL98}, provides an example of a localized disturbance flow. In HL$(0)$, the cluster grows by composing i.i.d.\ rotations of a fixed conformal slit map. Equivalently, particles attach at i.i.d.\ uniform locations in harmonic-measure coordinates, where the harmonic measure of a boundary arc gives the probability that the next particle attaches there. The cluster also has a tree structure, with fingers running from points on its boundary back to the initial boundary. Norris and Turner~\cite{NT12} showed that, in the small-particle limit, the harmonic measure flow converges to the coalescing Brownian flow on $\T$ and finitely many fingers converge to backward coalescing Brownian motions. For the radial, stationary~\cite{BPT22,BP25}, and cylindrical~\cite{PZ23,CPZ25} versions, path-Hausdorff convergence was established in~\cite{CLPZ26} for the full collections of harmonic measure paths to the Brownian web on $\R$ or the cylindrical Brownian web on $\T$, as well as for the full collections of fingers to geometric embeddings of the corresponding backward Brownian webs.

Rates of convergence have also been studied for related models. Dorogovtsev and Fomichov~\cite{DF16} obtained Wasserstein bounds between the laws of the images of a probability measure on $[0,1]$ at time one under a Harris flow with a compactly supported covariance function and the Arratia flow. Recently, Khanin and Li~\cite{KL24} established a power-law convergence rate in expected generalized L\'evy distance for diffusively rescaled compositions of i.i.d.\ nondecreasing piecewise constant maps converging to the coalescing Brownian flow on $\R$ at time one.

In this paper, we establish power-law convergence rates in expected generalized L\'evy distance from localized disturbance flows to coalescing Brownian flows on the line and the circle at fixed times. For the radial, stationary, and cylindrical HL$(0)$ models, we obtain power-law convergence rates for the rescaled harmonic measure flows, as well as a joint strong approximation of any fixed finite collection of fingers by backward coalescing Brownian motions at a power-law rate.

\subsection{Localized disturbance flows}\label{SS.setting}
In this section, we define localized disturbance flows and state their convergence rates. Let $\Xi$ be the line $\R$ or the circle $\T=\R/(2\pi\Z)$. For each $n\ge1$, let $g_n:\R\to\R$ be a nondecreasing right-continuous map, satisfying $g_n(x+2\pi)=g_n(x)+2\pi$ when $\Xi=\T$. Let $\Delta_n$ denote the deviation of $g_n$ from the identity and $g_{n,\theta}$ its translation by $\theta$:
\[
\Delta_n(x)=g_n(x)-x,\qquad g_{n,\theta}(x)=g_n(x-\theta)+\theta=x+\Delta_n(x-\theta).
\]
Set $j_n:=\|\Delta_n\|_\infty$, the maximal deviation of a single disturbance. Let $\mathcal P_n$ be a Poisson random measure on $\R\times\Xi$ with intensity $\rho_n\,dt\,\mu_\Xi(d\theta)$, where $\rho_n>0$, $\mu_{\R}(d\theta)=d\theta$, and $\mu_{\T}(d\theta)=d\theta/(2\pi)$ on $[0,2\pi)$. Its points specify the times and locations of the disturbances. On $\T$, ordering the points of $\mathcal P_n\cap((s,t]\times[0,2\pi))$ as $(t_1,\theta_1),\ldots,(t_k,\theta_k)$ with $t_1<\cdots<t_k$, we define
\[
\Phi^n_{s,t}=g_{n,\theta_k}\circ\cdots\circ g_{n,\theta_1}, \qquad \Phi^n_{s,s}=\id,
\]
so that $\Phi^n_{s,t}(x)$ gives the position at time $t$ of the path started at $(s,x)$. On $\R$, we first restrict $\mathcal P_n$ to $(s,t]\times[-R,R]$ to form the analogous finite composition, and assume that for each deterministic $(s,x)$ the resulting paths converge in probability, uniformly on compact time intervals as $R\to\infty$, to a limit $\Phi^n_{s,\cdot}(x)$. We further assume that $(\Phi^n_{s,t})_{s\le t}$ is a jointly measurable flow of nondecreasing right-continuous maps satisfying $\Phi^n_{s,u}=\Phi^n_{t,u}\circ\Phi^n_{s,t}$ for $s\le t\le u$, with adapted c\`adl\`ag paths and stationary independent increments. In both cases, we assume zero drift and a limiting variance rate $\sigma^2>0$, and define the covariance rate $K_n(h)$ by
\begin{equation*}
\int_\Xi\Delta_n(y)\,\mu_\Xi(dy)=0,\qquad
K_n(h):=\rho_n\int_\Xi\Delta_n(y)\Delta_n(y+h)\,\mu_\Xi(dy),
\qquad K_n(0)\longrightarrow\sigma^2.
\end{equation*}
On $\R$, the first integral is interpreted as $\lim_{R\to\infty}\int_{-R}^R\Delta_n(y)\,dy$.

For two points at $x$ and $x+d$ with $d>0$, define the quadratic variation rate $Q_n(d)$ of their gap in real coordinates and the rate $\Lambda_n(d)$ at which it jumps to zero by
\begin{align}
Q_n(d)&:=\rho_n\int_\Xi \bigl(\Delta_n(z+d)-\Delta_n(z)\bigr)^2\,\mu_\Xi(dz)=2\{K_n(0)-K_n(d)\},\label{eq:abstract-Q-covariance-identity}\\
\Lambda_n(d)&:=\rho_n\mu_\Xi\{z:g_n(z+d)=g_n(z)\}.\label{eq:abstract-Q-coalescence-rates}
\end{align}

To compare paths at least $r$ apart with independent motions, we bound the product of their deviations under the same disturbance. With $d_\Xi$ the usual distance on $\Xi$, set
\begin{equation}\label{eq:absolute-overlap-definitions}
\kappa_n(r):=\rho_n\sup_{d_\Xi(h,0)\ge r}\int_\Xi|\Delta_n(z+h)\Delta_n(z)|\,\mu_\Xi(dz).
\end{equation}
On $\T$, set $\kappa_n(r)=0$ for $r>\pi$. In particular, $|K_n(h)|\le\kappa_n(r)$ whenever $d_\Xi(h,0)\ge r$. To measure this overlap relative to $K_n(0)$, define
\begin{equation*}
\ell_n:=\inf\{\ell\in(0,1]:\kappa_n(\ell)\le\ell K_n(0)\}.
\end{equation*}
Monotonicity of $\kappa_n$ then gives
\begin{equation}\label{eq:localization-consequence}
\kappa_n(r)\le2\ell_n K_n(0)\qquad(r\ge2\ell_n).
\end{equation}

For gaps with small $Q_n(d)$, we require a lower bound on their rate $\Lambda_n(d)$ of jumping directly to zero. Fix $q_*\in(0,1)$ and define
\begin{equation}\label{eq:intrinsic-collapse-parameter}
\gamma_n:=\inf\{\Lambda_n(d):0<d\le1,\ Q_n(d)\le q_*K_n(0)\}.
\end{equation}

We impose the following conditions to control the localization and coalescence of the paths.
\begin{assumption}\label{ass:intrinsic-ldf-conditions}
As $n\to\infty$,
\begin{equation*}
j_n\longrightarrow0,\qquad \ell_n\longrightarrow0,\qquad \gamma_n\longrightarrow\infty.
\end{equation*}
\end{assumption}
\begin{remark}
The localization condition and the small-gap bound in~\cite[Definition~1.1(L3) and Assumption~1.2(I)]{CLPZ26} imply $\gamma_n\to\infty$ for sufficiently small $q_*$, while $\ell_n\to0$ requires a separate estimate of $\kappa_n$.
\end{remark}

Since the maps may have jumps, it is natural to allow small shifts when comparing them. For nondecreasing right-continuous maps $f,g:\R\to\R$, define
\begin{align}
\widetilde d(f,g)&:=\inf\{a>0: f(x-a)-a\le g(x)\le f(x+a)+a\text{ for all }x\in\R\}. \label{eq:global-levy-metric}
\end{align}
Truncating the values via $\chi_B(y):=(-B)\vee(y\wedge B)$, we define the generalized L\'evy distance
\begin{equation}\label{eq:generalized-levy-map-metric}
d(f,g):=\sum_{B=1}^{\infty}2^{-B}\bigl(1\wedge\widetilde d(\chi_B\circ f,\chi_B\circ g)\bigr).
\end{equation}
Let $\Phi^{\Xi,\sigma}$ be the coalescing Brownian flow on $\Xi$ with variance rate $\sigma^2$, taken in its right-continuous version as in~\cite{NT15}. On $\T$, we lift both flows to maps on $\R$ satisfying $f(x+2\pi)=f(x)+2\pi$, using the given $g_{n,\theta}$ for the disturbance flow and continuous Brownian paths from the same real starting points. The following theorem gives a convergence rate for localized disturbance flows at fixed times.

\begin{thm}\label{thm:main-ldf-rate}
Under Assumption~\ref{ass:intrinsic-ldf-conditions}, for every $T>0$, every $\alpha\in(0,1/32)$, and all sufficiently large $n$, there exists a common probability space on which
\begin{equation*}
\E\!\left[d\!\left(\Phi^n_{0,T},\Phi^{\Xi,\sigma}_{0,T}\right)\right]\le C_{T,\alpha}\varepsilon_n^\alpha,
\end{equation*}
where
\begin{equation}\label{eq:intrinsic-total-error}
\varepsilon_n:=j_n+\ell_n+\gamma_n^{-1/2}+|K_n(0)-\sigma^2|.
\end{equation}
\end{thm}

\subsection{Applications: Hastings--Levitov\texorpdfstring{$(0)$}{(0)}}\label{SS.HL-results}

We now turn to the radial, stationary, and cylindrical Hastings--Levitov$(0)$ models, following the constructions in~\cite{HL98,NT12,BPT22,PZ23,CLPZ26}.

\begin{figure}[htbp]
\centering
\definecolor{slitfill}{RGB}{236,240,243}
\definecolor{slitink}{RGB}{145,55,38}
\begin{tikzpicture}[
  font=\small, line cap=round, line join=round,
  boundary/.style={draw=black!85,line width=.8pt},
  slit/.style={draw=slitink,line width=1.5pt},
  map/.style={-{Stealth[length=1.8mm]},draw=black!75,line width=.5pt},
  label text/.style={font=\footnotesize,inner sep=1.1pt},
  pics/halfplane/.style={code={
    \fill[slitfill] (-1.06,-.43) rectangle (1.06,.53);
    \draw[boundary] (-1.06,-.43) -- (1.06,-.43);
  }},
  pics/cylinder/.style={code={
    \pic {halfplane};
    \draw[densely dashed,black!55] (-1.06,-.43) -- (-1.06,.53)
                                    ( 1.06,-.43) -- ( 1.06,.53);
  }},
  pics/exterior/.style={code={
    \fill[slitfill] (-1.06,-.55) rectangle (1.06,.55);
    \draw[boundary,fill=white] (-.17,0) circle[radius=.41];
  }}
]
  \draw[black!25,line width=.35pt] (9.12,-.56) -- (9.12,3.04);

  \begin{scope}[yshift=2.16cm]
    \pic at (0,0) {cylinder};
    \foreach \x/\coord in {-1.06/{-\pi N},0/0,1.06/{\pi N}}
      \node[label text,below] at (\x,-.46) {$\coord$};
    \fill (0,-.43) circle[radius=1pt];
    \pic at (3.6,0) {exterior};
    \fill (3.84,0) circle[radius=1pt] node[label text,right=1pt] {$1$};
    \pic at (7.2,0) {halfplane};
    \pic at (11,0) {halfplane};
    \foreach \x in {7.2,11}{
      \fill (\x,-.43) circle[radius=1pt];
      \node[label text,below] at (\x,-.46) {$0$};
    }
    \draw[map] (1.22,0) -- node[above] {$f_N$} (2.38,0);
    \draw[map] (4.82,0) -- node[above] {$g$} (5.98,0);
  \end{scope}

  \pic at (0,0) {cylinder};
  \pic at (3.6,0) {exterior};
  \pic at (7.2,0) {halfplane};
  \pic at (11,0) {halfplane};
  \foreach \x/\height in {0/\lambda,7.2/\delta,11/\lambda}{
    \draw[slit] (\x,-.43) -- (\x,.19);
    \fill[slitink] (\x,.19) circle[radius=1.25pt];
    \node[label text,right=2pt] at (\x,.19) {$\mathrm i\height$};
  }
  \draw[slit] (3.84,0) -- (4.31,0);
  \fill[slitink] (4.31,0) circle[radius=1.25pt];
  \node[label text,above=2pt] at (4.22,0) {$1+a$};
  \draw[map] (2.38,0) -- node[above] {$f_N^{-1}$} (1.22,0);
  \draw[map] (5.98,0) -- node[above] {$g^{-1}$} (4.82,0);
  \foreach \x/\slitmap in {0/{C^{N,\lambda}},3.6/{H^a},7.2/{\phi_\delta},11/{S^\lambda}}
    \draw[map] (\x,1.36) -- node[right=2pt] {$\slitmap$} (\x,.68);
\end{tikzpicture}
\caption{The basic slit maps $H^a$, $S^{\lambda}$ and $C^{N,\lambda}$. Here $a=e^{\lambda/N}-1$ and $\delta=a/(a+2)$.}
\label{fig:hl-basic-slits}
\end{figure}
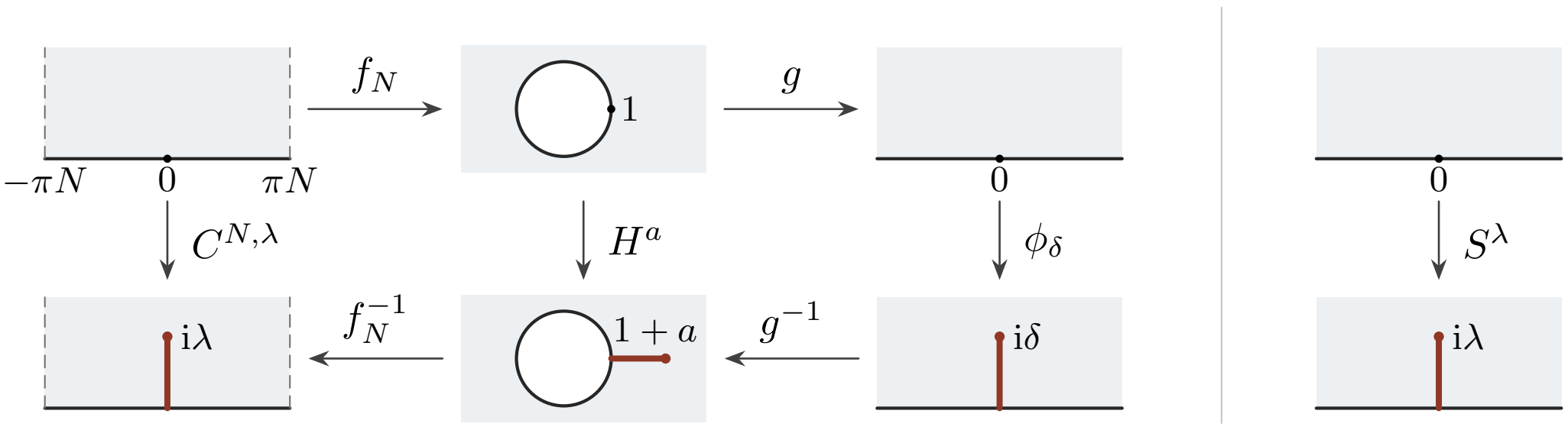

We begin with the slit maps of~\cite[Section~4.1]{CLPZ26}. For $N\in\N$, the radial, stationary, and cylindrical HL$(0)$ models (HL$(0)$, SHL$(0)$, and CHL$(0)$) grow in $\mathbb D_0:=\{z\in\C:|z|>1\}$, $\mathbb H:=\{z\in\C:\im z>0\}$, and $\T^N:=\mathbb H/(2\pi N\Z)$, respectively. Write $\T_N:=\R/(2\pi N\Z)$ for the boundary of $\T^N$. For $0<\delta<1$, we introduce the conformal maps
$f_N:\T^N\to\mathbb D_0$, $g:\mathbb D_0\to\mathbb H$, and $\phi_\delta:\mathbb H\to\mathbb H\setminus[0,\mathrm i\delta]$, given by
\[
f_N(z)=e^{-\mathrm iz/N},\qquad
g(z)=\mathrm i\,\frac{z-1}{z+1},\qquad
\phi_\delta(z)=\sqrt{(1-\delta^2)z^2-\delta^2}.
\]
For $a,\lambda>0$, the corresponding slit heights in $\mathbb H$ for HL$(0)$ and CHL$(0)$ are
\[
\delta_{\mathcal H}(a):=\frac{a}{a+2},\qquad
\delta_N(\lambda):=\tanh\left(\frac{\lambda}{2N}\right).
\]
The three basic slit maps (Figure~\ref{fig:hl-basic-slits}) are given by
\[
H^a(z)=g^{-1}\circ\phi_{\delta_{\mathcal H}(a)}\circ g(z),\quad
S^\lambda(z)=\sqrt{z^2-\lambda^2},\quad
C^{N,\lambda}(z)=f_N^{-1}\circ g^{-1}\circ \phi_{\delta_N(\lambda)}\circ g\circ f_N(z).
\]

\begin{figure}[!tbp]
\centering
\begin{minipage}[c]{.29\linewidth}
  \centering
  \IfFileExists{chl-simulation.pdf}{%
    \includegraphics[width=3.65cm,height=5.1cm]{chl-simulation.pdf}%
  }{\IfFileExists{chl-simulation.png}{%
    \includegraphics[width=3.65cm,height=5.1cm]{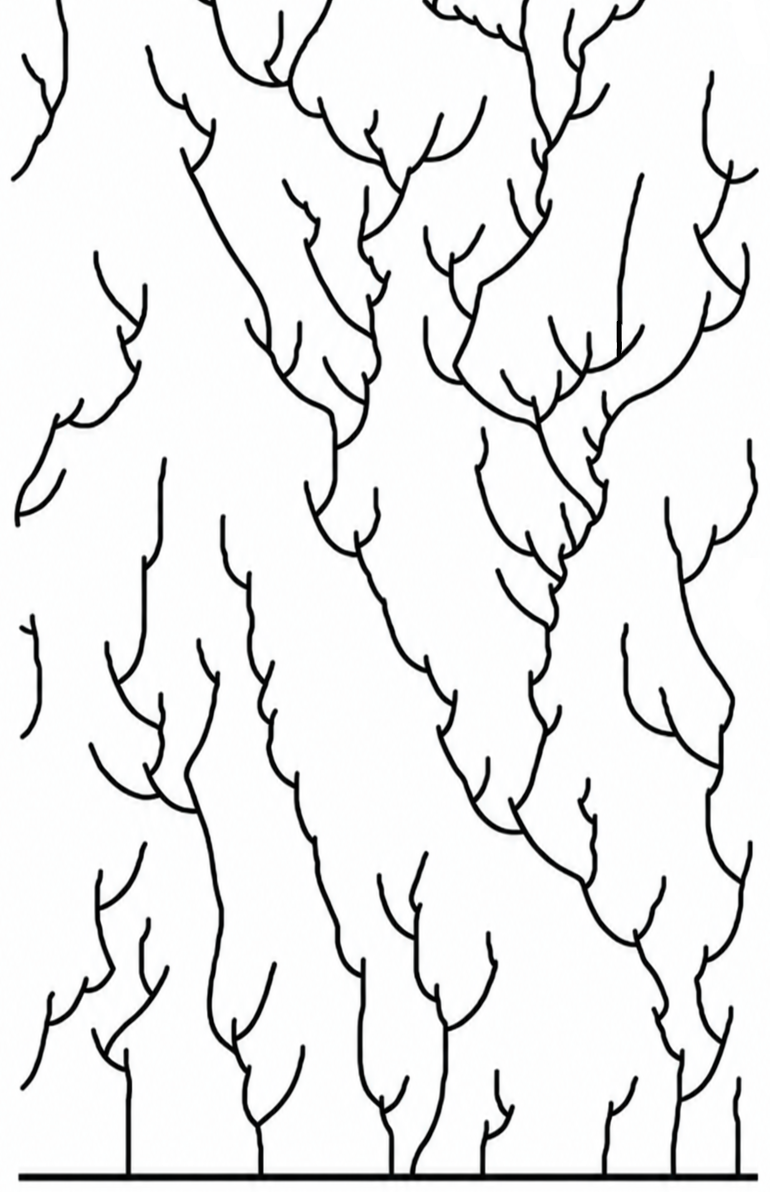}%
  }{%
    \PackageWarningNoLine{graphicx}{Figure 2(a) missing: upload chl-simulation.pdf or chl-simulation.png}%
    \parbox[c][5.1cm][c]{3.65cm}{\centering\footnotesize Figure 2(a) missing.\\Upload chl-simulation.pdf.}%
  }}
\end{minipage}\hspace{.035\linewidth}%
\begin{minipage}[c]{.60\linewidth}
  \centering
\resizebox{.98\linewidth}{!}{%
\definecolor{hmhighlight}{RGB}{145,55,38}
\begin{tikzpicture}[
    x=1cm,y=1cm,font=\small,line cap=round,line join=round,
    boundary/.style={draw=black!85,line width=.65pt},
    selected/.style={draw=hmhighlight,line width=1.35pt},
    labelmark/.style={circle,fill=hmhighlight,inner sep=0pt,minimum size=3.3pt}]
  \draw[boundary,fill=black!3] (0,0) circle[radius=.88];
  \draw[selected] (30:.88) arc[start angle=30,end angle=150,radius=.88];
  \draw[boundary] (0.42469,-0.77074) -- (0.56908,-1.03279);
  \draw[boundary] (0.81106,0.34145) -- (0.94950,0.40008) -- (1.09366,0.46183);
  \draw[selected] (-0.25220,0.84309) -- (-0.29617,0.98880) -- (-0.34279,1.14082);
  \draw[selected] (0.44026,0.76195) -- (0.47658,0.82558) -- (0.51546,0.89532) -- (0.55778,0.97266) -- (0.61402,1.07679);
  \draw[selected] (0.59537,1.04216) -- (0.60034,1.03973) -- (0.60556,1.03768) -- (0.61080,1.03607) -- (0.61607,1.03488) -- (0.62220,1.03398) -- (0.62772,1.03357) -- (0.63380,1.03353) -- (0.63872,1.03381) -- (0.64577,1.03463) -- (0.65140,1.03563) -- (0.65732,1.03701) -- (0.66353,1.03878) -- (0.67001,1.04097) -- (0.67676,1.04361) -- (0.68856,1.04905) -- (0.69596,1.05297) -- (0.70359,1.05739) -- (0.71679,1.06589) -- (0.73056,1.07585) -- (0.74488,1.08727) -- (0.75972,1.10013) -- (0.77509,1.11443) -- (0.79096,1.13014) -- (0.81069,1.15081);
  \draw[selected] (0.51429,0.89319) -- (0.50546,0.89847) -- (0.49706,0.90429) -- (0.48883,0.91084) -- (0.47970,0.91917) -- (0.47253,0.92658) -- (0.46527,0.93494) -- (0.45806,0.94415) -- (0.45100,0.95412) -- (0.44416,0.96476) -- (0.43758,0.97598) -- (0.43129,0.98771) -- (0.42336,1.00404) -- (0.41776,1.01675) -- (0.41245,1.02981) -- (0.40743,1.04320) -- (0.40119,1.06155) -- (0.39682,1.07566) -- (0.39273,1.09006) -- (0.38890,1.10475) -- (0.38419,1.12475) -- (0.38095,1.14007) -- (0.37701,1.16092) -- (0.37433,1.17686) -- (0.37111,1.19853) -- (0.36896,1.21509) -- (0.36643,1.23757) -- (0.36427,1.26050) -- (0.36247,1.28390) -- (0.36016,1.32596) -- (0.35929,1.35064) -- (0.35873,1.37578);
  \draw[boundary] (0.56597,-1.02715) -- (0.56421,-1.02832) -- (0.56261,-1.02981) -- (0.56099,-1.03190) -- (0.55980,-1.03399) -- (0.55788,-1.03933) -- (0.55681,-1.04522) -- (0.55639,-1.05293) -- (0.55671,-1.06117) -- (0.55780,-1.07106) -- (0.55939,-1.08064) -- (0.56219,-1.09383) -- (0.56532,-1.10627) -- (0.56922,-1.12005) -- (0.57388,-1.13519) -- (0.57934,-1.15171) -- (0.58558,-1.16960) -- (0.60039,-1.20949);
  \draw[boundary] (0.56856,-1.11783) -- (0.57549,-1.11598) -- (0.58187,-1.11458) -- (0.59588,-1.11243) -- (0.61072,-1.11137) -- (0.61823,-1.11128) -- (0.62629,-1.11150) -- (0.64166,-1.11276) -- (0.65114,-1.11408) -- (0.65858,-1.11540) -- (0.67429,-1.11897) -- (0.69105,-1.12393) -- (0.70882,-1.13042) -- (0.72436,-1.13709) -- (0.74055,-1.14497) -- (0.75735,-1.15412) -- (0.77474,-1.16456) -- (0.79272,-1.17632) -- (0.81126,-1.18943) -- (0.83037,-1.20390);
  \draw[selected] (0.35873,1.37551) -- (0.35947,1.37601) -- (0.36017,1.37749) -- (0.36148,1.38309) -- (0.36270,1.39217) -- (0.36392,1.40535) -- (0.36556,1.42869) -- (0.37071,1.51540) -- (0.37427,1.56940);
  \draw[boundary] (-0.75015,-0.46008) -- (-0.89640,-0.54908) -- (-1.05182,-0.64229);
  \draw[boundary] (-0.84725,-0.23786) -- (-0.86193,-0.24169) -- (-0.87618,-0.24486) -- (-0.89005,-0.24747) -- (-0.90657,-0.25002) -- (-0.92228,-0.25192) -- (-0.93961,-0.25351) -- (-0.95845,-0.25472) -- (-0.97449,-0.25539) -- (-1.00004,-0.25592) -- (-1.03183,-0.25591) -- (-1.06557,-0.25539) -- (-1.15489,-0.25330) -- (-1.20049,-0.25250) -- (-1.24846,-0.25213) -- (-1.29889,-0.25234);
  \draw[selected] (-0.34151,1.13669) -- (-0.34319,1.13635) -- (-0.34509,1.13632) -- (-0.34695,1.13662) -- (-0.34928,1.13737) -- (-0.35348,1.13952) -- (-0.35891,1.14349) -- (-0.36470,1.14875) -- (-0.37168,1.15607) -- (-0.37997,1.16570) -- (-0.38794,1.17563) -- (-0.40699,1.20096) -- (-0.43294,1.23723) -- (-0.47032,1.29085) -- (-0.52565,1.37111);
  \draw[boundary] (-1.04541,-0.63847) -- (-1.04713,-0.63617) -- (-1.04954,-0.63408) -- (-1.05243,-0.63243) -- (-1.05574,-0.63123) -- (-1.05908,-0.63053) -- (-1.06310,-0.63016) -- (-1.06784,-0.63025) -- (-1.07190,-0.63067) -- (-1.07639,-0.63146) -- (-1.08132,-0.63264) -- (-1.08669,-0.63426) -- (-1.09250,-0.63635) -- (-1.10541,-0.64200) -- (-1.11744,-0.64830) -- (-1.13060,-0.65606) -- (-1.14485,-0.66528) -- (-1.16018,-0.67591) -- (-1.17659,-0.68789) -- (-1.19407,-0.70117) -- (-1.21649,-0.71871) -- (-1.27508,-0.76580);
  \draw[selected] (0.38082,1.14073) -- (0.38861,1.14248) -- (0.39538,1.14432) -- (0.40401,1.14710) -- (0.41066,1.14957) -- (0.41791,1.15261) -- (0.42564,1.15624) -- (0.43372,1.16046) -- (0.44204,1.16526) -- (0.45048,1.17060) -- (0.45896,1.17643) -- (0.46740,1.18267) -- (0.47575,1.18925) -- (0.49209,1.20321) -- (0.51178,1.22159) -- (0.53440,1.24432) -- (0.55616,1.26733) -- (0.58423,1.29808) -- (0.61852,1.33656) -- (0.66992,1.39514) -- (0.71598,1.44830) -- (0.75691,1.49629) -- (0.79609,1.54313);
  \draw[selected] (0.78397,1.52854) -- (0.78706,1.52623) -- (0.79045,1.52423) -- (0.79466,1.52234) -- (0.79848,1.52109) -- (0.80306,1.52008) -- (0.80730,1.51953) -- (0.81606,1.51936) -- (0.82187,1.51986) -- (0.82663,1.52057) -- (0.83721,1.52300) -- (0.84922,1.52694) -- (0.86035,1.53152) -- (0.87503,1.53872) -- (0.88837,1.54621) -- (0.90272,1.55511) -- (0.91807,1.56547) -- (0.93441,1.57731) -- (0.95173,1.59064) -- (0.97004,1.60547) -- (0.98931,1.62180);
  \draw[selected] (0.68779,1.41568) -- (0.69924,1.40628) -- (0.71113,1.39758) -- (0.72377,1.38935) -- (0.73499,1.38280) -- (0.74754,1.37622) -- (0.76121,1.36981) -- (0.77575,1.36375) -- (0.79092,1.35814) -- (0.80651,1.35301) -- (0.82764,1.34689) -- (0.84361,1.34280) -- (0.86496,1.33792) -- (0.88634,1.33361) -- (0.90780,1.32978) -- (0.92937,1.32642) -- (0.95115,1.32350) -- (0.97319,1.32105) -- (0.99555,1.31910) -- (1.01829,1.31768) -- (1.03562,1.31700) -- (1.05910,1.31662) -- (1.07701,1.31676) -- (1.09519,1.31727) -- (1.11363,1.31819) -- (1.13864,1.32003) -- (1.15772,1.32190) -- (1.17708,1.32420) -- (1.19671,1.32693) -- (1.22332,1.33124) -- (1.24360,1.33499) -- (1.26417,1.33917) -- (1.28502,1.34380);
  \draw[boundary] (-1.21723,-0.25231) -- (-1.21762,-0.26023) -- (-1.21869,-0.26834) -- (-1.22061,-0.27705) -- (-1.22313,-0.28510) -- (-1.22674,-0.29391) -- (-1.23028,-0.30086) -- (-1.23459,-0.30799) -- (-1.23970,-0.31517) -- (-1.24561,-0.32228) -- (-1.25232,-0.32923) -- (-1.25979,-0.33592) -- (-1.26798,-0.34228) -- (-1.27382,-0.34631) -- (-1.28312,-0.35203) -- (-1.29300,-0.35733) -- (-1.30344,-0.36220) -- (-1.31068,-0.36521) -- (-1.32196,-0.36940) -- (-1.33370,-0.37319) -- (-1.34589,-0.37663) -- (-1.35851,-0.37973) -- (-1.37156,-0.38253) -- (-1.38502,-0.38506) -- (-1.39891,-0.38736) -- (-1.42795,-0.39137) -- (-1.46402,-0.39535) -- (-1.50252,-0.39890) -- (-1.57446,-0.40488);
  \draw[selected] (-0.52264,1.36672) -- (-0.52473,1.36560) -- (-0.52715,1.36491) -- (-0.53029,1.36468) -- (-0.53326,1.36494) -- (-0.53692,1.36573) -- (-0.54041,1.36688) -- (-0.54789,1.37024) -- (-0.55730,1.37577) -- (-0.56705,1.38257) -- (-0.57849,1.39157) -- (-0.58936,1.40091) -- (-0.60405,1.41446) -- (-0.61770,1.42781) -- (-0.63263,1.44308) -- (-0.64884,1.46030) -- (-0.66631,1.47947) -- (-0.68503,1.50057) -- (-0.70497,1.52360) -- (-0.72610,1.54851);
  \draw[boundary] (-1.24852,-0.25213) -- (-1.24886,-0.25570) -- (-1.24953,-0.25831) -- (-1.25077,-0.26132) -- (-1.25261,-0.26447) -- (-1.25497,-0.26751) -- (-1.25770,-0.27031) -- (-1.26069,-0.27282) -- (-1.26708,-0.27695) -- (-1.27036,-0.27860) -- (-1.27693,-0.28115) -- (-1.28340,-0.28283) -- (-1.28972,-0.28376) -- (-1.29585,-0.28403) -- (-1.30180,-0.28370) -- (-1.30757,-0.28284) -- (-1.31318,-0.28148) -- (-1.31865,-0.27968) -- (-1.32664,-0.27621) -- (-1.33445,-0.27188) -- (-1.34214,-0.26679) -- (-1.34980,-0.26099) -- (-1.36009,-0.25228) -- (-1.37332,-0.23999) -- (-1.40521,-0.20866) -- (-1.42150,-0.19301) -- (-1.43918,-0.17682) -- (-1.45441,-0.16361) -- (-1.47066,-0.15028) -- (-1.48354,-0.14027) -- (-1.50166,-0.12695) -- (-1.51597,-0.11703) -- (-1.53601,-0.10394) -- (-1.55717,-0.09106) -- (-1.57944,-0.07843) -- (-1.60282,-0.06608) -- (-1.62732,-0.05405) -- (-1.65292,-0.04234) -- (-1.67963,-0.03098) -- (-1.70742,-0.01997);
  \node[labelmark] at (30:.88) {};
  \node[labelmark] at (150:.88) {};
  \node[anchor=west] at (.85,.72) {$e^{\mathrm i x_1}$};
  \node[anchor=east] at (-.83,.52) {$e^{\mathrm i x_2}$};
  \draw[-{Stealth[length=2mm]},line width=.65pt]
    (1.76,.07) -- node[above=3pt] {$(\mathcal H_u^a)^{-1}$} (3.53,.07);
  \begin{scope}[xshift=5.25cm]
    \draw[boundary,fill=black!3] (0,0) circle[radius=.88];
    \draw[black!50,densely dashed,line width=.4pt] (9.20268:.88) -- (0,0) -- (151.62960:.88);
    \draw[-{Stealth[length=1.25mm,width=1mm]},draw=hmhighlight,line width=.56pt]
      (9.20268:.36) arc[start angle=9.20268,end angle=151.62960,radius=.36];
    \draw[selected] (9.20268:.88) arc[start angle=9.20268,end angle=151.62960,radius=.88];
    \node[labelmark] at (9.20268:.88) {};
    \node[labelmark] at (151.62960:.88) {};
    \node[anchor=west] at (.98,.20) {$e^{\mathrm i y_1}$};
    \node[anchor=east] at (-.92,.43) {$e^{\mathrm i y_2}$};
  \end{scope}
\end{tikzpicture}%
}
\end{minipage}

\smallskip
\begin{minipage}[t]{.29\linewidth}
  \centering\small (a) CHL$(0)$ simulation
\end{minipage}\hspace{.035\linewidth}%
\begin{minipage}[t]{.60\linewidth}
  \centering\small (b) harmonic measure in HL$(0)$
\end{minipage}
\caption{(a) A CHL$(0)$ simulation from~\cite[Figure~1(a)]{CLPZ26}.
(b) The highlighted initial arc and the particles rooted on it correspond to the arc of attachment labels from $y_1$ to $y_2$, where $x_1<x_2<x_1+2\pi$ and $y_j=\arg[(\mathcal H_u^a)^{-1}(e^{\mathrm ix_j})]$, with both angles taken from the same nondecreasing lift. The next particle attaches to the highlighted set with probability $(y_2-y_1)/(2\pi)$.}
\label{fig:hl-harmonic-measure}
\end{figure}

By rotation or translation, we obtain the slit maps at arbitrary boundary points:
\[
\begin{aligned}
H_\theta^a(z)&=e^{\mathrm i\theta}H^a(e^{-\mathrm i\theta}z),
\quad \theta\in\T,
&\qquad S_x^\lambda(z)&=x+S^\lambda(z-x),\quad x\in\R,\\
C_x^{N,\lambda}(z)&=x+C^{N,\lambda}(z-x),
\quad x\in\T_N.
\end{aligned}
\]
We mainly follow~\cite[Definition~4.1]{CLPZ26} in constructing the three HL$(0)$ processes from these slit maps. Figure~\ref{fig:hl-harmonic-measure}(a) shows a simulation of CHL$(0)$.

\begin{definition}
\begin{enumerate}[label=\textup{(\roman*)},leftmargin=2.2em,itemsep=3pt]

\item \emph{HL$(0)$.} Let $\mathcal P^{\mathcal H}$ be a Poisson point process on $\R_+\times\T$ with intensity $du\,d\theta/(2\pi)$. Let $\mathcal P^{\mathcal H}\cap((0,u]\times\T)=\{(u_i,\theta_i):1\le i\le k\}$, where $0<u_1<\cdots<u_k\le u$. For slit length $a>0$, 
\[
\mathcal H_u^a=H_{\theta_1}^a\circ\cdots\circ H_{\theta_k}^a.
\]

\item \emph{SHL$(0)$.} Fix slit length $\lambda>0$ and let $\mathcal P^{\mathcal S}$ be a Poisson point process on $\R_+\times\R$ with intensity $du\,dx$. For $u\ge0$ and $z\in\mathbb H$, set $A_{u,m}=\mathcal P^{\mathcal S}\cap((0,u]\times[-m,m])$. Then
\[
\mathcal S_u^\lambda(z)
=z+\lim_{m\to\infty}\sum_{(v,x)\in A_{u,m}}
\bigl[\mathcal S_{v-}^\lambda(S_x^\lambda(z))-\mathcal S_{v-}^\lambda(z)\bigr].
\]

\item \emph{CHL$(0)$.} Let $\mathcal P^{\mathcal C,N}$ be a Poisson point process on $\R_+\times\T_N$ with intensity $du\,dx$. Let $\mathcal P^{\mathcal C,N}\cap((0,u]\times\T_N)=\{(u_i,x_i):1\le i\le k\}$, where $0<u_1<\cdots<u_k\le u$. For slit height $\lambda>0$, 
\[
\mathcal C_u^{N,\lambda}=C_{x_1}^{N,\lambda}\circ\cdots\circ C_{x_k}^{N,\lambda}.
\]

\end{enumerate}
\end{definition}

\begin{remark}
    The existence and uniqueness in distribution of SHL$(0)$ were established in~\cite[Theorems~3.1 and~4.3]{BPT22}.
\end{remark}

\medskip

\noindent\textbf{Harmonic measure flows.} At time $u$, the harmonic measure coordinates are given by the boundary values of $\arg\circ(\mathcal H_u^a)^{-1}$, $(\mathcal S_u^\lambda)^{-1}$, and $N^{-1}(\mathcal C_u^{N,\lambda})^{-1}$ in HL$(0)$, SHL$(0)$, and CHL$(0)$, respectively. Figure~\ref{fig:hl-harmonic-measure}(b) illustrates this boundary correspondence in HL$(0)$. In HL$(0)$ and CHL$(0)$, the probability that the next particle attaches to an arm (a particle attached to the initial boundary together with all particles growing from it) is the length of its corresponding arc on $\T$ divided by $2\pi$. In SHL$(0)$, the length of the corresponding interval on $\R$ gives the attachment rate. To describe the evolution of these arcs and intervals, fix $\eta,\lambda>0$ and, for $0\le s\le t$, define the rescaled harmonic measure flow $\mathrm{HM}_{s,t}^{\mathcal A,N}$ for $\mathcal A\in\{\mathcal H,\mathcal S,\mathcal C\}$, corresponding to HL$(0)$, SHL$(0)$, and CHL$(0)$, respectively, by
\begin{equation}\label{eq:rescaled-boundary-transition}
\mathrm{HM}_{s,t}^{\mathcal A,N}(x)=\begin{cases}
\arg[(\mathcal H_{N^3t}^{\eta/N})^{-1}(\mathcal H_{N^3s}^{\eta/N}(e^{\mathrm ix}))],&\mathcal A=\mathcal H,\\
N^{-1}(\mathcal S_{N^2t}^{\lambda})^{-1}(\mathcal S_{N^2s}^{\lambda}(Nx)),&\mathcal A=\mathcal S,\\
N^{-1}(\mathcal C_{N^2t}^{N,\lambda})^{-1}(\mathcal C_{N^2s}^{N,\lambda}(Nx)),&\mathcal A=\mathcal C.
\end{cases}
\end{equation}
We take right-continuous boundary values of the compositions, distinguishing the two sides of each slit. On $\T$, we compose the real-valued representatives of the one-slit boundary maps, choosing the representative for a slit at rescaled coordinate $\theta$ to fix $\theta+\pi$. Set $\Xi_{\mathcal H}=\Xi_{\mathcal C}=\T$ and $\Xi_{\mathcal S}=\R$. The limiting flow is $\Phi^{\Xi_{\mathcal A},\sigma_{\mathcal A}}$, with variance rate
\begin{equation}\label{growth-rates-variance}
\sigma_{\mathcal H}^2=\frac{2\eta^3}{3\pi},\qquad
\sigma_{\mathcal S}^2=\sigma_{\mathcal C}^2=\frac{4\lambda^3}{3}.
\end{equation}
The following theorem gives a convergence rate for harmonic measure flows at fixed times.
\begin{thm}\label{thm:hl-map-rate}
For each $\mathcal A\in\{\mathcal H,\mathcal S,\mathcal C\}$, every fixed $T>0$, every $\alpha\in(0,1/47)$ and all sufficiently large $N$, there exists a common probability space on which
\begin{equation}\label{eq:hl-map-rate}
\E\!\left[d\!\left(\mathrm{HM}_{0,T}^{\mathcal A,N},\Phi^{\Xi_{\mathcal A},\sigma_{\mathcal A}}_{0,T}\right)\right]\le C_{T,\mathcal A,\alpha}N^{-\alpha}.
\end{equation}
\end{thm}
\medskip

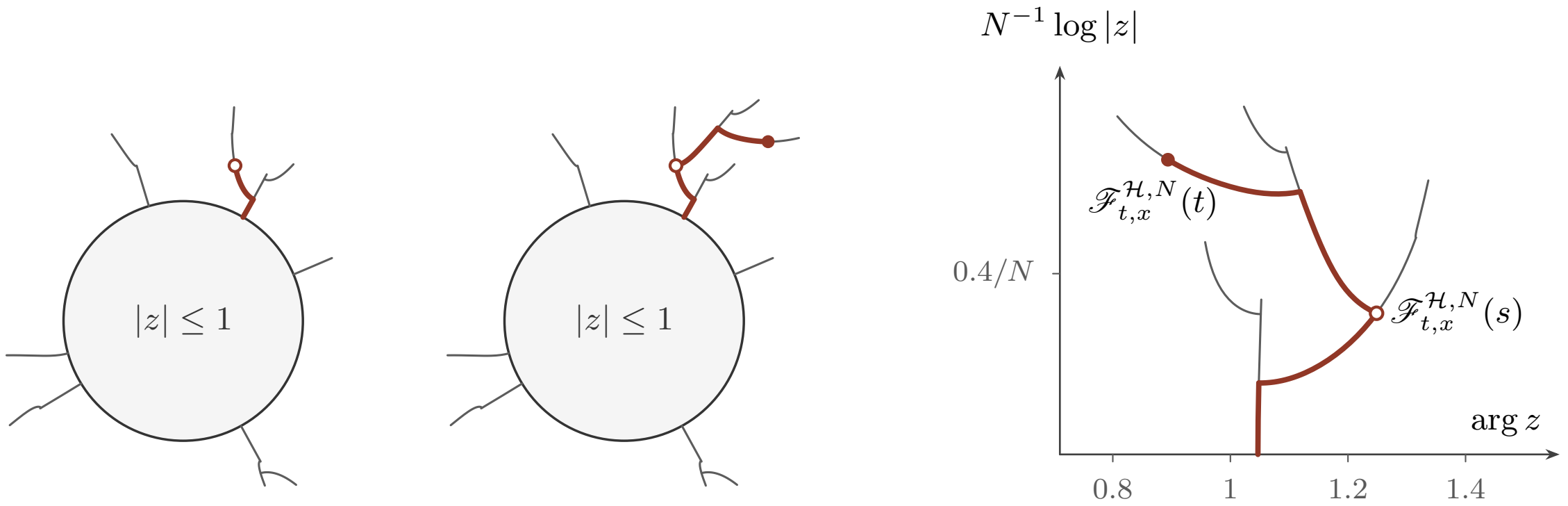
\begin{figure}[!tbp]
\centering
\definecolor{fingerink}{RGB}{145,55,38}
\begin{tikzpicture}[
  line cap=round,line join=round,font=\small,
  particle/.style={draw=black!64,line width=.58pt},
  finger/.style={draw=fingerink,line width=1.45pt},
  ancestor/.style={draw=fingerink,fill=white,line width=.8pt},
  axis/.style={draw=black!75,-{Stealth[length=1.35mm]},line width=.5pt}]
  \def\earlyParticles{%
    \draw[particle] (0.482600,-0.875841) -- (0.643149,-1.167211) -- (0.646684,-1.173627);
    \draw[particle] (0.921656,0.388008) -- (1.079051,0.454669) -- (1.242791,0.524812);
    \draw[particle] (-0.286596,0.958051) -- (-0.335883,1.121422) -- (-0.388080,1.291694) --
      (-0.389530,1.296389);
    \draw[particle] (0.500300,0.865852) -- (0.541349,0.937769) -- (0.584420,1.014990) --
      (0.676554,1.184274) -- (0.697747,1.223625);
    \draw[particle] (0.676554,1.184274) -- (0.687712,1.179328) -- (0.699438,1.176125) --
      (0.712066,1.174569) -- (0.724982,1.174714) -- (0.738558,1.176526) -- (0.752694,1.180025) --
      (0.767298,1.185202) -- (0.782794,1.192273) -- (0.798121,1.200726) -- (0.813741,1.210703) --
      (0.830102,1.222498) -- (0.846698,1.235734) -- (0.863988,1.250748) -- (0.882413,1.267972) --
      (0.901496,1.286982) -- (0.921239,1.307740);
    \draw[particle] (0.584420,1.014990) -- (0.571734,1.022732) -- (0.559211,1.031962) --
      (0.547175,1.042521) -- (0.535845,1.054168) -- (0.524799,1.067301) -- (0.514242,1.081674) --
      (0.503891,1.097689) -- (0.493940,1.115098) -- (0.484496,1.133690) -- (0.475372,1.153865) --
      (0.466899,1.174896) -- (0.458892,1.197223) -- (0.451414,1.220735) -- (0.444631,1.244864) --
      (0.438402,1.270064) -- (0.432746,1.296281) -- (0.427378,1.325192) -- (0.422630,1.355455) --
      (0.418523,1.387015) -- (0.415114,1.419305) -- (0.412332,1.452840) -- (0.410147,1.488091) --
      (0.408582,1.525007) -- (0.407653,1.563076) -- (0.407648,1.563391);
    \draw[particle] (0.643149,-1.167211) -- (0.640509,-1.169076) -- (0.638175,-1.171628) --
      (0.636243,-1.174780) -- (0.634659,-1.178637) -- (0.632710,-1.188021) -- (0.632300,-1.199798) --
      (0.633431,-1.213858) -- (0.636118,-1.230334) -- (0.640352,-1.249160) -- (0.646093,-1.270256) --
      (0.652889,-1.292326) -- (0.661111,-1.316835) -- (0.682258,-1.374421);
    \draw[particle] (0.646093,-1.270256) -- (0.661744,-1.266468) -- (0.677741,-1.264055) --
      (0.694644,-1.262907) -- (0.712400,-1.263098) -- (0.730384,-1.264649) -- (0.748024,-1.267431) --
      (0.766547,-1.271642) -- (0.784758,-1.277020) -- (0.803250,-1.283686) -- (0.822012,-1.291633) --
      (0.841037,-1.300851) -- (0.860863,-1.311634) -- (0.880926,-1.323698) -- (0.901227,-1.337011) --
      (0.922296,-1.351925) -- (0.943603,-1.368063);
    \draw[particle] (0.407653,1.563076) -- (0.408466,1.563625) -- (0.409246,1.565215) --
      (0.410741,1.571512) -- (0.413570,1.597252) -- (0.425312,1.783407);
    \draw[particle] (-0.852445,-0.522816) -- (-1.014553,-0.621487) -- (-1.187970,-0.725537) --
      (-1.195251,-0.729876);
    \draw[particle] (-0.962779,-0.270291) -- (-0.979203,-0.274581) -- (-0.995809,-0.278284) --
      (-1.030328,-0.284129) -- (-1.067871,-0.288089) -- (-1.108751,-0.290261) -- (-1.138324,-0.290838)
      -- (-1.173247,-0.290800) -- (-1.363680,-0.286940) -- (-1.420445,-0.286506) --
      (-1.476012,-0.286752);
    \draw[particle] (-0.388080,1.291694) -- (-0.392188,1.291281) -- (-0.396984,1.292490) --
      (-0.402255,1.295280) -- (-0.407985,1.299535) -- (-0.414474,1.305439) -- (-0.422102,1.313420) --
      (-0.439981,1.334853) -- (-0.461836,1.363824) -- (-0.490868,1.404372) -- (-0.597334,1.558083);
    \draw[particle] (-1.187970,-0.725537) -- (-1.189825,-0.723034) -- (-1.192413,-0.720719) --
      (-1.195543,-0.718858) -- (-1.199165,-0.717467) -- (-1.207680,-0.716109) -- (-1.217567,-0.716605)
      -- (-1.228959,-0.718962) -- (-1.241161,-0.722998) -- (-1.254463,-0.728739) --
      (-1.269282,-0.736403) -- (-1.283917,-0.744996) -- (-1.299359,-0.754920) -- (-1.335954,-0.780894)
      -- (-1.380916,-0.815560) -- (-1.448949,-0.870227);}
  \def\lateParticles{%
    \draw[particle] (0.432746,1.296281) -- (0.448290,1.300075) -- (0.463036,1.304945) --
      (0.478731,1.311526) -- (0.494831,1.319793) -- (0.510867,1.329545) -- (0.526520,1.340471) --
      (0.542805,1.353208) -- (0.560291,1.368260) -- (0.577449,1.384198) -- (0.595808,1.402281) --
      (0.639727,1.448511) -- (0.697085,1.512294) -- (0.781576,1.608724) -- (0.839268,1.675749) --
      (0.890873,1.736975) -- (0.904646,1.753562);
    \draw[particle] (0.890873,1.736975) -- (0.898264,1.732065) -- (0.906658,1.728718) --
      (0.916292,1.726843) -- (0.927116,1.726539) -- (0.938645,1.727799) -- (0.951194,1.730628) --
      (0.964706,1.735039) -- (0.978653,1.740814) -- (0.993437,1.748064) -- (1.009513,1.757055) --
      (1.026374,1.767534) -- (1.043991,1.779457) -- (1.062340,1.792777) -- (1.081918,1.807860) --
      (1.124219,1.842956);
    \draw[particle] (0.781576,1.608724) -- (0.796880,1.596293) -- (0.814007,1.584183) --
      (0.831295,1.573575) -- (0.850975,1.563142) -- (0.871239,1.553911) -- (0.892838,1.545452) --
      (0.916315,1.537560) -- (0.941990,1.530159) -- (0.971800,1.522821) -- (1.004539,1.515974) --
      (1.038037,1.510060) -- (1.072320,1.505059) -- (1.105611,1.501224) -- (1.138330,1.498474) --
      (1.170760,1.496785) -- (1.202535,1.496159) -- (1.233835,1.496544) -- (1.264786,1.497898) --
      (1.295995,1.500223) -- (1.328002,1.503582) -- (1.360313,1.507934) -- (1.392953,1.513270) --
      (1.426422,1.519671) -- (1.460252,1.527045);}
  \def\earlyTrace{%
    \draw[finger] (0.500300,0.865852) -- (0.541349,0.937769) -- (0.584420,1.014990);
    \draw[finger] (0.584420,1.014990) -- (0.571734,1.022732) -- (0.559211,1.031962) --
      (0.547175,1.042521) -- (0.535845,1.054168) -- (0.524799,1.067301) -- (0.514242,1.081674) --
      (0.503891,1.097689) -- (0.493940,1.115098) -- (0.484496,1.133690) -- (0.475372,1.153865) --
      (0.466899,1.174896) -- (0.458892,1.197223) -- (0.451414,1.220735) -- (0.444631,1.244864) --
      (0.438402,1.270064) -- (0.432746,1.296281);}
  \def\lateTrace{%
    \draw[finger] (0.432746,1.296281) -- (0.448290,1.300075) -- (0.463036,1.304945) --
      (0.478731,1.311526) -- (0.494831,1.319793) -- (0.510867,1.329545) -- (0.526520,1.340471) --
      (0.542805,1.353208) -- (0.560291,1.368260) -- (0.577449,1.384198) -- (0.595808,1.402281) --
      (0.639727,1.448511) -- (0.697085,1.512294) -- (0.781576,1.608724);
    \draw[finger] (0.781576,1.608724) -- (0.796880,1.596293) -- (0.814007,1.584183) --
      (0.831295,1.573575) -- (0.850975,1.563142) -- (0.871239,1.553911) -- (0.892838,1.545452) --
      (0.916315,1.537560) -- (0.941990,1.530159) -- (0.971800,1.522821) -- (1.004539,1.515974) --
      (1.038037,1.510060) -- (1.072320,1.505059) -- (1.105611,1.501224) -- (1.138330,1.498474) --
      (1.170760,1.496785) -- (1.202535,1.496159);}
  \def\armInChart{%
    \draw[particle] (1.046851,0.000000) -- (1.047222,0.076148) -- (1.048369,0.158044) --
      (1.051761,0.310350) -- (1.052555,0.342585);
    \draw[particle] (1.051761,0.310350) -- (1.047461,0.310626) -- (1.043218,0.311233) --
      (1.039046,0.312161) -- (1.034621,0.313514) -- (1.030636,0.315069) -- (1.026438,0.317066) --
      (1.022373,0.319371) -- (1.018448,0.321963) -- (1.014670,0.324822) -- (1.010769,0.328176) --
      (1.007303,0.331527) -- (1.003741,0.335367) -- (0.997139,0.343684) -- (0.990810,0.353387) --
      (0.985023,0.364099) -- (0.979783,0.375726) -- (0.974943,0.388560) -- (0.970649,0.402150) --
      (0.966669,0.417208) -- (0.963132,0.433278) -- (0.959954,0.450693) -- (0.957089,0.469782);
    \draw[particle] (1.048369,0.158044) -- (1.054311,0.158077) -- (1.061050,0.158449) --
      (1.067692,0.159162) -- (1.074200,0.160194) -- (1.080545,0.161513) -- (1.087461,0.163302) --
      (1.094123,0.165367) -- (1.100522,0.167664) -- (1.107323,0.170440) -- (1.113806,0.173404) --
      (1.120583,0.176833) -- (1.127011,0.180395) -- (1.139936,0.188474) -- (1.152912,0.197824) --
      (1.166127,0.208654) -- (1.178945,0.220468) -- (1.191602,0.233478) -- (1.203670,0.247220) --
      (1.215631,0.262250) -- (1.227102,0.278122) -- (1.238041,0.294746) -- (1.248593,0.312331) --
      (1.258440,0.330295) -- (1.267871,0.349106) -- (1.276843,0.368668) -- (1.285331,0.388894) --
      (1.293443,0.410025) -- (1.301240,0.432262) -- (1.308663,0.455478) -- (1.315677,0.479558) --
      (1.315729,0.479746);
    \draw[particle] (1.315677,0.479558) -- (1.315325,0.479905) -- (1.315096,0.480763) --
      (1.315070,0.484007) -- (1.315610,0.489220) -- (1.316745,0.496697) -- (1.329799,0.566610) --
      (1.336686,0.606183);
    \draw[particle] (1.248593,0.312331) -- (1.244265,0.314928) -- (1.238745,0.318595) --
      (1.229824,0.325455) -- (1.225159,0.329553) -- (1.220805,0.333731) -- (1.216753,0.337951) --
      (1.212087,0.343240) -- (1.203948,0.353691) -- (1.196523,0.364760) -- (1.189321,0.377076) --
      (1.182135,0.391051) -- (1.174921,0.406848) -- (1.167961,0.423766) -- (1.160712,0.443057) --
      (1.153003,0.465291) -- (1.144834,0.490568) -- (1.136239,0.518779) -- (1.127237,0.549875) --
      (1.118544,0.581396) -- (1.107028,0.625961) -- (1.096892,0.668911) -- (1.094517,0.679637);
    \draw[particle] (1.096892,0.668911) -- (1.092373,0.668411) -- (1.087588,0.668916) --
      (1.082778,0.670403) -- (1.078004,0.672799) -- (1.073142,0.676155) -- (1.068242,0.680468) --
      (1.063348,0.685720) -- (1.058649,0.691669) -- (1.054007,0.698449) -- (1.049302,0.706268) --
      (1.044835,0.714611) -- (1.040345,0.723937) -- (1.035860,0.734238) -- (1.031516,0.745204) --
      (1.027207,0.757084) -- (1.023050,0.769546);
    \draw[particle] (1.118544,0.581396) -- (1.106884,0.578772) -- (1.100601,0.577767) --
      (1.094371,0.577039) -- (1.082217,0.576357) -- (1.069852,0.576601) -- (1.056829,0.577803) --
      (1.043555,0.579942) -- (1.029743,0.583053) -- (1.015241,0.587189) -- (0.999524,0.592573) --
      (0.983543,0.598923) -- (0.967480,0.606160) -- (0.951421,0.614272) -- (0.936009,0.622948) --
      (0.921410,0.632059) -- (0.907261,0.641820) -- (0.893774,0.652078) -- (0.881741,0.662107) --
      (0.870164,0.672620) -- (0.859032,0.683606) -- (0.848168,0.695240) -- (0.837601,0.707505) --
      (0.827353,0.720379) -- (0.817442,0.733838) -- (0.807753,0.748045);}
  \def\traceInChart{%
    \draw[finger] (1.046851,0.000000) -- (1.047222,0.076148) -- (1.048369,0.158044);
    \draw[finger] (1.048369,0.158044) -- (1.054311,0.158077) -- (1.061050,0.158449) --
      (1.067692,0.159162) -- (1.074200,0.160194) -- (1.080545,0.161513) -- (1.087461,0.163302) --
      (1.094123,0.165367) -- (1.100522,0.167664) -- (1.107323,0.170440) -- (1.113806,0.173404) --
      (1.120583,0.176833) -- (1.127011,0.180395) -- (1.139936,0.188474) -- (1.152912,0.197824) --
      (1.166127,0.208654) -- (1.178945,0.220468) -- (1.191602,0.233478) -- (1.203670,0.247220) --
      (1.215631,0.262250) -- (1.227102,0.278122) -- (1.238041,0.294746) -- (1.248593,0.312331);
    \draw[finger] (1.248593,0.312331) -- (1.244265,0.314928) -- (1.238745,0.318595) --
      (1.229824,0.325455) -- (1.225159,0.329553) -- (1.220805,0.333731) -- (1.216753,0.337951) --
      (1.212087,0.343240) -- (1.203948,0.353691) -- (1.196523,0.364760) -- (1.189321,0.377076) --
      (1.182135,0.391051) -- (1.174921,0.406848) -- (1.167961,0.423766) -- (1.160712,0.443057) --
      (1.153003,0.465291) -- (1.144834,0.490568) -- (1.136239,0.518779) -- (1.127237,0.549875) --
      (1.118544,0.581396);
    \draw[finger] (1.118544,0.581396) -- (1.106884,0.578772) -- (1.100601,0.577767) --
      (1.094371,0.577039) -- (1.082217,0.576357) -- (1.069852,0.576601) -- (1.056829,0.577803) --
      (1.043555,0.579942) -- (1.029743,0.583053) -- (1.015241,0.587189) -- (0.999524,0.592573) --
      (0.983543,0.598923) -- (0.967480,0.606160) -- (0.951421,0.614272) -- (0.936009,0.622948) --
      (0.921410,0.632059) -- (0.907261,0.641820) -- (0.893774,0.652078);}
  \foreach \offset/\stage in {0/0,4.20/1}{
    \begin{scope}[xshift=\offset cm,x=1.14cm,y=1.14cm]
      \filldraw[fill=black!4,draw=black!80,line width=.65pt] (0,0) circle[radius=1.14cm];
      \node[font=\footnotesize,text=black!80] at (0,0) {$|z|\le1$};
      \earlyParticles
      \ifnum\stage=1 \lateParticles\fi
      \earlyTrace
      \ifnum\stage=1 \lateTrace\fi
      \draw[ancestor] (0.432746,1.296281) circle[radius=1.6pt];
      \ifnum\stage=1 \fill[fingerink] (1.202535,1.496159) circle[radius=1.75pt];\fi
    \end{scope}}
  \begin{scope}[shift={(8.35,-1.27)}]
    \begin{scope}[x=5.60cm,y=4.30cm]
      \begin{scope}[shift={(-.71,0)}]
        \draw[axis] (.71,0) -- (1.56,0) node[above left=1pt,font=\footnotesize] {$\arg z$};
        \draw[axis] (.71,0) -- (.71,.86) node[above=2pt,font=\footnotesize] {$N^{-1}\log|z|$};
        \foreach \k in {.8,1.0,1.2,1.4}
          \draw[black!65,line width=.4pt] (\k,0) -- ++(0,-.016)
            node[below=1pt,font=\scriptsize] {$\pgfmathprintnumber{\k}$};
        \draw[black!65,line width=.4pt] (.71,.4) -- ++(-.012,0)
          node[left=1pt,font=\scriptsize] {$0.4/N$};
        \armInChart
        \traceInChart
        \draw[ancestor] (1.248593,0.312331) circle[radius=1.7pt];
        \fill[fingerink] (0.893774,0.652078) circle[radius=1.85pt];
        \node[anchor=west,font=\footnotesize,inner sep=1.5pt,xshift=2pt] at (1.248593,0.312331) {$\mathscr F_{t,x}^{\mathcal H,N}(s)$};
        \node[anchor=north,font=\footnotesize,inner sep=1.5pt,xshift=-4pt,yshift=-4pt] at (0.893774,0.652078) {$\mathscr F_{t,x}^{\mathcal H,N}(t)$};
      \end{scope}
    \end{scope}
  \end{scope}
  \node[font=\small] at (0,-2.02) {(a) Time $s$, 13 particles};
  \node[font=\small] at (4.20,-2.02) {(b) Time $t$, 16 particles};
  \node[font=\small] at (10.65,-2.02) {(c)  Finger in rescaled coordinates};
\end{tikzpicture}
\caption{A finger in HL$(0)$ and the corresponding $\mathscr F_{t,x}^{\mathcal H,N}$. The two points in (c) show the positions of the finger at times $s$ and $t$.}
\label{fig:finger-path}
\end{figure}

\noindent\textbf{Fingers.} We use the following rescaled coordinates:
\[
\Gamma_N^{\mathcal H}(z):=(\arg z,N^{-1}\log|z|),\qquad
\Gamma_N^{\mathcal A}(z):=(N^{-1}\rea z,N^{-2}\im z),
\quad \mathcal A\in\{\mathcal S,\mathcal C\},
\]
where the first coordinate is taken modulo $2\pi$ when $\Xi_{\mathcal A}=\T$. 
For $(t,x)\in[0,\infty)\times\Xi_{\mathcal A}$, define the boundary point with rescaled harmonic-measure coordinate $x$ at rescaled time $t$ by
\[
z_{t,x}^{\mathcal H,N}:=\mathcal H_{N^3t}^{\eta/N}(e^{\mathrm i x}),\qquad
z_{t,x}^{\mathcal S,N}:=\mathcal S_{N^2t}^{\lambda}(Nx),\qquad
z_{t,x}^{\mathcal C,N}:=\mathcal C_{N^2t}^{N,\lambda}(Nx).
\]
The \emph{finger} $\mathscr F_{t,x}^{\mathcal A,N}$ is the image under $\Gamma_N^{\mathcal A}$ of the unique path from $z_{t,x}^{\mathcal A,N}$ back to the initial boundary. For $0\le s\le t$, follow this path until it first meets the aggregate at rescaled time $s$, and let $\mathscr F_{t,x}^{\mathcal A,N}(s)$ denote the rescaled position of this first point (Figure~\ref{fig:finger-path}). 

For a finite collection of terminal points $(t_i,x_i)\in[0,\infty)\times\Xi_{\mathcal A}$, $1\le i\le m$, let $(W_i)_{i=1}^m$ be backward coalescing Brownian motions on $\Xi_{\mathcal A}$ of variance rate $\sigma_{\mathcal A}^2$, with $W_i(t_i)=x_i$. Define the rescaled Brownian graph of $W_i$ by
\[
\mathcal B_i:=\{(W_i(s),v_{\mathcal A}s):0\le s\le t_i\},
\]
where
\[
v_{\mathcal H}:=\frac{\eta^2}{4},
\qquad
v_{\mathcal S}=v_{\mathcal C}:=\frac{\pi\lambda^2}{2}.
\]
On $\Xi_{\mathcal A}\times[0,\infty)$, define the metric
\[
d_\times((x,t),(y,s))
:=d_{\Xi_{\mathcal A}}(x,y)\vee|t-s|,
\]
and denote the induced Hausdorff distance by $d_{\rm H}$. The following theorem gives a joint strong approximation of finitely many fingers.
\begin{thm}\label{thm:fingers}
Fix $T>0$, $\mathcal A\in\{\mathcal H,\mathcal S,\mathcal C\}$, and an integer $m\ge1$. For any deterministic terminal points $(t_i,x_i)\in[0,T]\times\Xi_{\mathcal A}$, $1\le i\le m$, we can construct $(W_i)_{i=1}^m$ and the corresponding HL(0) processes for all $N$ on a common probability space such that, for every $\varepsilon>0$,
\[
\P\!\left\{\max_{1\le i\le m}d_{\rm H}\bigl(\mathscr F_{t_i,x_i}^{\mathcal A,N},\mathcal B_i\bigr)>C_\varepsilon N^{-1/2}\right\}\le\varepsilon
\]
for some $C_\varepsilon>0$ and all sufficiently large $N$, uniformly over the terminal points.
\end{thm}
\begin{remark}[Tail bounds for fingers]\label{rem:single-finger}
In fact, we can construct a common probability space such that, for $m=1$ and every $D>0$,
\[
\P\left\{
d_{\rm H}\bigl(\mathscr F_{t_1,x_1}^{\mathcal A,N},
\mathcal B_1\bigr)>C_DN^{-1}\log N
\right\}
\le C_DN^{-D}.
\]
For $m\ge2$ and any $a,b>0$ with $a+b<1/2$,
\[
\P\left\{
\max_{1\le i\le m}
d_{\rm H}\bigl(\mathscr F_{t_i,x_i}^{\mathcal A,N},
\mathcal B_i\bigr)>CN^{-a}
\right\}
\le CN^{-b}.
\]
Here $C_D,C>0$ and the bounds hold for all sufficiently large $N$.
\end{remark}

\subsection{Proof outline and structure}\label{SS.proof-outline}
We first \emph{decouple} finitely many disturbance paths by approximating them with independent copies. To ensure independence, each point of the original Poisson measure is used for at most one of these copies, while independent Poisson measures are used elsewhere. Since the disturbances are localized, the errors remain small with high probability as long as each disturbance path stays sufficiently far from all paths with smaller index.

The next step is a \emph{Brownian approximation}. Using a Koml\'os--Major--Tusn\'ady (KMT) approximation for L\'evy martingales~\cite{D11}, we approximate the independent paths by independent Brownian motions of variance rate $K_n(0)$ and control the error from replacing this rate by $\sigma^2$. Together with the first step, we approximate each disturbance path up to the first time it is within a prescribed distance of a path with a smaller index.

To extend the approximation beyond these times, we estimate the probability that two adjacent paths remain distinct after a given time and the probability that three initially separated paths coalesce within a short time of their first meeting. Following~\cite[Section~4]{KL24}, we use these estimates and bounds on short-time increments to obtain a \emph{strong approximation} of disturbance paths by coalescing Brownian motions throughout a fixed time interval. For the three HL$(0)$ models, the convergence rates for harmonic measure flows follow by applying these results to their time-reversed generalized inverses. For the fingers, we use estimates on the growth of the aggregate to compare each finger with the graph of its backward disturbance path. We then approximate these paths by backward coalescing Brownian motions, using error estimates while the paths are separated and a maximal inequality for small gaps.

Section~\ref{S.decoupling} constructs independent processes and uses them to approximate disturbance paths by independent Brownian motions. Section~\ref{S.comparison} uses estimates on coalescence times to establish a strong approximation by coalescing Brownian motions. Sections~\ref{S.maps}--\ref{S.fingers} prove Theorems~\ref{thm:main-ldf-rate}, \ref{thm:hl-map-rate}, and \ref{thm:fingers}, respectively.

\medskip

\noindent\textbf{Conventions.} Unless otherwise stated, $c,C>0$ denote constants independent of $n$, $N$, the number of paths, and their initial positions. For a fixed number of fingers, the constants may depend on that number. $O_{\mathcal K}(\cdot)$ denotes a bound uniform over parameters in a fixed compact set $\mathcal K$. 

\medskip
\noindent{\textbf{Acknowledgements.}}
The author thanks Guanyi Chen, Xinyi Li, Eviatar B. Procaccia, and Jinjiong Yu for  inspiring
discussions and helpful comments. The author is supported by the Beijing Natural Science Foundation (JQ26001) and the National Key R\&D Program of China (No.\ 2021YFA1002700).

\medskip
    
\noindent{\textbf{Statement on AI use.}} All mathematical results, research ideas, and the overall proof strategy and framework were developed by the author. In particular, the author independently developed an initial draft of the coupling construction in Section~\ref{S.decoupling} last year and discovered that the proof framework of~\cite{KL24} could be adapted to the present problem. ChatGPT was used only to assist with language polishing, figure generation, proofreading, and checking and refining mathematical derivations. The author takes full responsibility for the content of the paper.

\section{Decoupling and Brownian approximation}\label{S.decoupling}

In this section, we construct independent Brownian motions to approximate the deviations of finitely many disturbance paths from their initial positions, with the error controlled until each path comes close to one with a smaller index.

\subsection{Coupling with independent processes}
\label{SS.poisson-decoupling}

We first approximate the deviations of finitely many paths from their initial positions by independent copies of a path started at zero and then estimate the errors. Fix $n$ and initial positions $x_0,\ldots,x_{m-1}$. Define $X_i(t)=\Phi^n_{0,t}(x_i)$ and the centered Poisson measure $\widetilde{\mathcal P}_n(ds,d\theta):=\mathcal P_n(ds,d\theta)-\rho_n\,ds\,\mu_\Xi(d\theta)$. By the zero drift assumption,
\begin{equation}\label{eq:original-poisson-paths}
X_i(t)-x_i=\int_{(0,t]}\int_\Xi \Delta_n(X_i(s-)-\theta)\,d\widetilde{\mathcal P}_n(s,\theta).
\end{equation}
On $\R$, the zero drift assumption and $\Delta_n\in L^2(\R)$ give $\int_{x-R}^{x+R}\Delta_n(y)\,dy\to0$ uniformly for bounded $x$ by the Cauchy--Schwarz inequality. The convergence of the truncated paths, continuity of translations in $L^2(\R)$ and the Poisson isometry then give~\eqref{eq:original-poisson-paths} by passing to the limit.
To approximate the deviations $X_i-x_i$ by independent processes, we introduce mutually independent Poisson measures $\mathcal P_{n,0},\ldots,\mathcal P_{n,m-1}$ with the same intensity as $\mathcal P_n$ and independent of $\mathcal P_n$. Let $\mathcal G_t$ be the filtration generated by all these Poisson measures and an independent $\sigma$-field $\mathcal G_0$, with the $x_i$ $\mathcal G_0$-measurable. At each $(s,\theta)$, the approximation of $X_i$ uses either $\mathcal P_n$ or $\mathcal P_{n,i}$, with $\mathcal P_n$ used for at most one $i$. Since the disturbances are localized, we can make this choice so that the errors are small when the paths are well separated. Let $H_i=H_i(s,\theta)\in\{0,1\}$ be predictable indicators, with $H_i=1$ when we use $\mathcal P_n$ and $H_i=0$ when we use $\mathcal P_{n,i}$. We require that
\begin{equation}\label{eq:disjoint-predictable-assignment}
H_i(s,\theta)H_j(s,\theta)=0,\qquad i\ne j,
\end{equation}
$\P\otimes ds\otimes\mu_\Xi$-almost everywhere. Set $a_i=a_i(s,\theta):=\Delta_n(X_i(s-)-\theta)$ and define
\begin{equation*}
\begin{aligned}
L_i(t)=\int_{(0,t]}\int_\Xi a_iH_i\,d\widetilde{\mathcal P}_n+\int_{(0,t]}\int_\Xi a_i(1-H_i)\,d\widetilde{\mathcal P}_{n,i},\quad E_i(t)=X_i(t)-x_i-L_i(t).
\end{aligned}
\end{equation*}
To identify the law of the $L_i$, define for $z\in\R$
\begin{equation}\label{eq:one-point-levy-exponent}
\psi_n(z)=\rho_n\int_\Xi\bigl(e^{\mathrm iz\Delta_n(u)}-1-\mathrm iz\Delta_n(u)\bigr)\,\mu_\Xi(du).
\end{equation}
The following proposition identifies the joint law of the $L_i$ and gives a representation of the errors.

\begin{proposition}\label{prop:poisson-refilling}
For every $0\le s<t$ and $z_0,\ldots,z_{m-1}\in\R$,
\begin{equation}\label{eq:joint-characteristic-function}
\E\!\left[\exp\!\left(\mathrm i\sum_{j=0}^{m-1}z_j(L_j(t)-L_j(s))\right)\middle|\mathcal G_s\right]
=\prod_{j=0}^{m-1}e^{(t-s)\psi_n(z_j)}.
\end{equation}
In particular, the $L_i$ are independent L\'evy processes, jointly independent of $\mathcal G_0$, with $L_i\overset{d}{=}X_i-x_i$. Moreover, the $E_i$ are square-integrable $\mathcal G_t$-martingales satisfying
\begin{align}
E_i(t)&=\int_{(0,t]}\int_\Xi a_i(1-H_i)\,d(\widetilde{\mathcal P}_n-\widetilde{\mathcal P}_{n,i}), \label{eq:exact-refilling-error}\\
\langle E_i\rangle_t&=2\rho_n\int_0^t\int_\Xi a_i^2(1-H_i)\,\mu_\Xi(d\theta)\,ds. \label{eq:exact-refilling-bracket}
\end{align}
\end{proposition}
\begin{proof}
By translation invariance,
\[
\rho_n\int_\Xi a_i(s,\theta)^2\,\mu_\Xi(d\theta)=K_n(0).
\]
Since $a_i$ and $H_i$ are predictable and $H_i\in\{0,1\}$, all the Poisson integrals above are square-integrable martingales on finite time intervals. Almost surely, the Poisson measures have no common jump times. On $\R$, this follows by considering their restrictions to $[-k,k]$ for $k\in\N$.
Let $L(t)=(L_0(t),\ldots,L_{m-1}(t))$. For $z=(z_0,\ldots,z_{m-1})\in\R^m$, the predictable finite-variation part of $e^{\mathrm iz\cdot L(t)}$ in It\^o's formula has integrand $e^{\mathrm iz\cdot L(s-)}$ times
\begin{align*}
&\rho_n\int_\Xi\Bigl[e^{\mathrm i\sum_i z_i a_iH_i}-1-\mathrm i\sum_i z_i a_iH_i+\sum_i\bigl(e^{\mathrm iz_i a_i(1-H_i)}-1-\mathrm iz_i a_i(1-H_i)\bigr)\Bigr]\,\mu_\Xi(d\theta)\\
&\quad=\rho_n\int_\Xi\sum_i\bigl[H_i+(1-H_i)\bigr]\bigl(e^{\mathrm iz_i a_i}-1-\mathrm iz_i a_i\bigr)\,\mu_\Xi(d\theta)\\
&\quad=\sum_i\rho_n\int_\Xi\bigl(e^{\mathrm iz_i a_i}-1-\mathrm iz_i a_i\bigr)\,\mu_\Xi(d\theta)=\sum_i\psi_n(z_i),
\end{align*}
where the first equality uses~\eqref{eq:disjoint-predictable-assignment} and $H_i\in\{0,1\}$, and the last uses translation invariance; these integrals are finite since $|e^{\mathrm iv}-1-\mathrm iv|\le v^2/2$ for $v\in\R$. Thus
\[
M_z(t):=\exp\left\{\mathrm iz\cdot L(t)-t\sum_i\psi_n(z_i)\right\}
\]
is a local martingale bounded on each finite time interval, hence a martingale. For $0\le s<t$,
\[
\E\!\left[e^{\mathrm iz\cdot(L(t)-L(s))}\mid\mathcal G_s\right]=e^{(t-s)\sum_i\psi_n(z_i)}\frac{\E[M_z(t)\mid\mathcal G_s]}{M_z(s)}=\prod_i e^{(t-s)\psi_n(z_i)}.
\]
This proves~\eqref{eq:joint-characteristic-function}. The $L_i$ are therefore independent L\'evy processes. Taking $m=1$ and $H_0\equiv1$ gives the same exponent for $X_i-x_i$, so $L_i\overset{d}{=}X_i-x_i$.

Subtracting $L_i$ from~\eqref{eq:original-poisson-paths} gives~\eqref{eq:exact-refilling-error}. Since $\mathcal P_n$ and $\mathcal P_{n,i}$ are independent, the two integrals in~\eqref{eq:exact-refilling-error} have zero quadratic covariation; using $(1-H_i)^2=1-H_i$, we obtain~\eqref{eq:exact-refilling-bracket}.
\end{proof}

In approximating $X_i$, we use the original Poisson measure only up to the first time $X_i$ comes within distance $L$ of a path with a smaller index. For $L>0$, with $L<\pi$ on $\T$, define the stopping times
\begin{equation}\label{eq:ranked-original-removal}
\zeta_i^X(L):=\inf\left\{t\ge0:\min_{0\le k<i}d_\Xi(X_i(t),X_k(t))\le L\right\},\qquad \zeta_0^X(L):=\infty.
\end{equation}
For $s>0$, let $I(s):=\{0\le i<m:s\le\zeta_i^X(L)\}$, where the indicators $\ind_{\{i\in I(s)\}}$ are predictable. By the definition of $\zeta_i^X(L)$,
\begin{equation}\label{eq:active-separation}
d_\Xi(X_i(s-),X_j(s-))\ge L,\qquad i,j\in I(s),\quad i\ne j,
\end{equation}
$\P\otimes ds$-almost everywhere. Using the positions at time $s-$ allows the assignment to include the jump at $\zeta_i^X(L)$. To minimize $\sum_{i\in I(s)}a_i^2(1-H_i)$, we assign each Poisson point to the path on which it has the largest effect:
\[
i_*(s,\theta):=\min\operatorname*{arg\,max}_{j\in I(s)}|a_j(s,\theta)|,\qquad H_i(s,\theta):=\ind_{\{i=i_*(s,\theta)\}}.
\]
Since $0\in I(s)$, $i_*$ is well defined. The indicators $H_i$ are predictable and satisfy~\eqref{eq:disjoint-predictable-assignment}. For $s>\zeta_i^X(L)$, we have $H_i(s,\theta)=0$, so $L_i$ continues using only $\widetilde{\mathcal P}_{n,i}$. To estimate the errors, set
\begin{equation}\label{eq:poisson-tail-definitions}
V_n(r):=\rho_n\int_{\{d_\Xi(u,0)\ge r\}}\Delta_n(u)^2\,\mu_\Xi(du).
\end{equation}
We give two upper bounds on the error.
\begin{corollary}\label{cor:local-poisson-decoupling}
For $H_i(s,\theta)=\ind_{\{i=i_*(s,\theta)\}}$ and all $T,e>0$,
\[
\P\!\left\{\max_{i<m}\sup_{t\le T\wedge\zeta_i^X(L)}|E_i(t)|>e\right\} \le\frac{8mT}{e^2}\min\{V_n(L/3),(m-1)\kappa_n(L)\}.
\]
\end{corollary}
\begin{proof}
By~\eqref{eq:active-separation}, at most one $i\in I(s)$ satisfies $d_\Xi(X_i(s-),\theta)<L/3$. Since $i_*$ maximizes $|a_i|$ over $I(s)$,
\begin{align*}
\sum_{i\in I(s)}a_i^2(1-H_i)=\sum_{i\in I(s)}a_i^2-\max_{i\in I(s)}a_i^2\le\sum_{i\in I(s)}a_i^2\ind_{\{d_\Xi(X_i(s-),\theta)\ge L/3\}}.
\end{align*}
Moreover, if $i\in I(s)$ and $H_i=0$, then $i_*\ne i$ and $|a_i|\le|a_{i_*}|$. It follows that
\[
\sum_{i\in I(s)}a_i^2(1-H_i)\le\sum_{i\in I(s)}\sum_{j\in I(s)\setminus\{i\}}|a_i a_j|.
\]
By translation invariance, for each $i\in I(s)$,
\[
\rho_n\int_\Xi a_i^2\ind_{\{d_\Xi(X_i(s-),\theta)\ge L/3\}}\,\mu_\Xi(d\theta)=V_n(L/3).
\]
For distinct $i,j\in I(s)$, \eqref{eq:active-separation} and \eqref{eq:absolute-overlap-definitions} give
\[
\rho_n\int_\Xi |a_i a_j|\,\mu_\Xi(d\theta)\le\kappa_n(L).
\]
Combining the two bounds above with the $L^2$ maximal inequality and \eqref{eq:exact-refilling-bracket}, we obtain
\begin{align*}
\P\!\left\{\max_{i<m}\sup_{t\le T\wedge\zeta_i^X(L)}|E_i(t)|>e\right\}&\le\frac{4}{e^2}\sum_{i<m}\E\!\left[\langle E_i\rangle_{T\wedge\zeta_i^X(L)}\right]\\
&=\frac{8\rho_n}{e^2}\E\!\left[\int_0^T\int_\Xi\sum_{i\in I(s)}a_i^2(1-H_i)\,\mu_\Xi(d\theta)\,ds\right]\\
&\le\frac{8}{e^2}\int_0^T m\min\{V_n(L/3),(m-1)\kappa_n(L)\}\,ds\\
&=\frac{8mT}{e^2}\min\{V_n(L/3),(m-1)\kappa_n(L)\}.
\end{align*}
\end{proof}

\subsection{Brownian approximation}
\label{SS.strong-approximation}

We now use the independent processes $L_i$ to approximate the deviations $X_i-x_i$ by independent Brownian motions via a KMT approximation for L\'evy martingales. Set $v_n:=|\sqrt{K_n(0)}-\sigma|$.
\begin{proposition}\label{prop:brownian-approximation}
There exist constants $C,c>0$ such that for all sufficiently large $n$, all $m\ge1$, all initial positions, $T,L>0$ (with $L<\pi$ on $\T$), and
\begin{equation}\label{eq:kmt-threshold}
e\ge Cj_n\log\left(\mathrm e+\frac{TK_n(0)}{j_n^2}\right),
\end{equation}
on an extension of the probability space there exist independent standard Brownian motions $(\beta_i)_{i<m}$, independent of $\mathcal G_0$, such that $B_i(t):=x_i+\sigma\beta_i(t)$ satisfy
\begin{equation}\label{eq:active-brownian-approximation}
\begin{aligned}
&\P\!\left\{\max_{i<m}\sup_{t\le T\wedge\zeta_i^X(L)}|X_i(t)-B_i(t)|>2e\right\}\\
&\quad\le Cm\exp\{-ce/j_n\}+4m\exp\{-ce^2/(Tv_n^2)\}+\frac{8mT}{e^2}\min\{V_n(L/3),(m-1)\kappa_n(L)\},
\end{aligned}
\end{equation}
with the second term zero when $v_n=0$.
\end{proposition}
\begin{proof}
By Proposition~\ref{prop:poisson-refilling}, the $L_i$ are independent L\'evy martingales with exponent~\eqref{eq:one-point-levy-exponent}. Their common L\'evy measure $\nu_n$ is the image of $\rho_n\mu_\Xi$ under $\Delta_n$, restricted to $\R\setminus\{0\}$. Thus
\[
\nu_n(\R\setminus[-j_n,j_n])=0,\qquad
\int_\R z^2\,\nu_n(dz)
=\rho_n\int_\Xi\Delta_n(y)^2\,\mu_\Xi(dy)
=K_n(0).
\]
By the KMT approximation for L\'evy martingales~\cite[Theorem~6.1]{D11}, we can construct a process $Z$ with the law of $L_0$ and a standard Brownian motion $\beta$ on a common probability space such that
\[
\E\!\left[\exp\left\{\frac{c_1}{j_n}\sup_{t\le T}|Z(t)-\sqrt{K_n(0)}\beta(t)|\right\}\right]
\le\left(\mathrm e+\frac{TK_n(0)}{j_n^2}\right)^{c_2}.
\]
By Markov's inequality and~\eqref{eq:kmt-threshold}, for $C$ sufficiently large and $c>0$ sufficiently small,
\begin{align*}
\P\!\left\{\sup_{t\le T}|Z(t)-\sqrt{K_n(0)}\beta(t)|>e/2\right\}&\le\exp\left\{-\frac{c_1e}{2j_n}+c_2\log\left(\mathrm e+\frac{TK_n(0)}{j_n^2}\right)\right\}\le\exp\{-ce/j_n\}.
\end{align*}
Since
\[
\sup_{t\le T}|Z(t)-\sigma\beta(t)|
\le\sup_{t\le T}|Z(t)-\sqrt{K_n(0)}\beta(t)|
+v_n\sup_{t\le T}|\beta(t)|,
\]
the reflection principle gives
\begin{align*}
\P\!\left\{\sup_{t\le T}|Z(t)-\sigma\beta(t)|>e\right\}
&\le\exp\{-ce/j_n\}
+\P\!\left\{v_n\sup_{t\le T}|\beta(t)|>e/2\right\}\\
&\le\exp\{-ce/j_n\}+4\exp\{-ce^2/(Tv_n^2)\}.
\end{align*}
To preserve the joint law of the $X_i$ and $L_i$, let $Q(\ell,\cdot)$ be the conditional law of $\beta$ given $Z=\ell$ in the above coupling. Extend the original probability space and, conditionally on the original variables, sample the $\beta_i$ independently with laws $Q(L_i,\cdot)$. Since the $L_i$ are mutually independent and jointly independent of $\mathcal G_0$, for bounded measurable functions $f_i$ on the corresponding path spaces,
\begin{align*}
\E\!\left[\prod_{i<m}f_i(L_i,\beta_i)\mid\mathcal G_0\right]=\E\!\left[\prod_{i<m}\int f_i(L_i,b)\,Q(L_i,db)\mid\mathcal G_0\right]=\prod_{i<m}\E[f_i(Z,\beta)].
\end{align*}
Hence the pairs $(L_i,\beta_i)$ are mutually independent, jointly independent of $\mathcal G_0$, and each has the law of $(Z,\beta)$. Setting $B_i(t)=x_i+\sigma\beta_i(t)$, we have
\[
X_i(t)-B_i(t)=E_i(t)+L_i(t)-\sigma\beta_i(t).
\]
Consequently,
\begin{align*}
&\P\!\left\{\max_{i<m}\sup_{t\le T\wedge\zeta_i^X(L)}|X_i(t)-B_i(t)|>2e\right\}\\
&\quad\le\P\!\left\{\max_{i<m}\sup_{t\le T\wedge\zeta_i^X(L)}|E_i(t)|>e\right\}
+\sum_{i<m}\P\!\left\{\sup_{t\le T}|L_i(t)-\sigma\beta_i(t)|>e\right\}.
\end{align*}
Combining the preceding bound with Corollary~\ref{cor:local-poisson-decoupling} gives~\eqref{eq:active-brownian-approximation}.
\end{proof}

\section{Coalescence and strong approximation}
\label{S.comparison}

We combine Proposition~\ref{prop:brownian-approximation} with estimates on coalescence times to obtain a strong approximation of finitely many disturbance paths by coalescing Brownian motions. We use the natural filtrations of $\mathcal P_n$ and the Brownian motions separately, denoting the former by $\mathcal F_t$. By~\cite[equation~(3.1)]{CLPZ26}, the strong Markov property and spatial homogeneity, for any finite $\mathcal F_t$-stopping time $\tau$, any $\mathcal F_\tau$-measurable index $i$, and any $h>0$,
\begin{equation}\label{eq:original-fourth-moment}
\begin{aligned}
\E\!\left[\sup_{0\le s\le h}|X_i(\tau+s)-X_i(\tau)|^4\mid\mathcal F_\tau\right]
&\le C\left(h^2K_n(0)^2+hj_n^2K_n(0)\right)\\
&\le C(h^2+j_n^2h),
\end{aligned}
\end{equation}
where we used $K_n(0)\to\sigma^2$.
\subsection{Small-gap coalescence}
We give an upper bound on the tail probability of the coalescence time of two disturbance paths. Let $\tau_{\rm coal}$ be the first meeting time of two disturbance paths started at distance $d\in(0,1]$.
\begin{lemma}\label{lem:intrinsic-one-gap-estimates}
Suppose $\gamma_n>0$ and $j_n\le1$. For every $T>0$ and all $j_n^2\le t\le T$,
\[
\P\{\tau_{\rm coal}>t\}\le C_T\left[1\wedge\left(\frac d{\sqrt t}+\frac1{\gamma_n t}\right)\right].
\]
At any finite $\mathcal F_t$-stopping time $\tau$, the same bound holds for $\P\{\tau_{\rm coal}>\tau+t\mid\mathcal F_\tau\}$ with $d$ equal to the distance at $\tau$, provided $0<d\le1$.
\end{lemma}
\begin{proof}
Fix $j_n^2\le t\le T$ and set $R=\sqrt t\wedge1$. If $d\ge R$, the bound follows directly since $d/\sqrt t\ge(1\vee\sqrt T)^{-1}$, so we focus on $d<R$. Let $D$ be the gap between the two ordered paths, with $D_0=d$, choosing the shorter arc initially on $\T$. Then $D$ is a nonnegative martingale with jumps of size at most $2j_n$ and $d\langle D\rangle_s=Q_n(D_{s-})\,ds$. By~\eqref{eq:abstract-Q-covariance-identity}--\eqref{eq:abstract-Q-coalescence-rates}, $x^2\Lambda_n(x)\le Q_n(x)<\infty$ for $x>0$. Hence, by the definition of $\gamma_n$ in~\eqref{eq:intrinsic-collapse-parameter},
\begin{equation}\label{eq:intrinsic-gap-generator-lower-bound}
\frac{Q_n(x)}{q_*K_n(0)}+\gamma_n^{-1}\Lambda_n(x)\ge1,\qquad 0<x\le1,
\end{equation}
where $\gamma_n^{-1}=0$ if $\gamma_n=\infty$.
As in~\cite[proof of Lemma~3.6]{CLPZ26}, let $\tau_R:=\inf\{s\ge0:D_s\notin(0,R)\}$. We have $0\le D_{s\wedge\tau_R}\le R+2j_n$, and the optional stopping theorem gives $\E[D_{s\wedge\tau_R}]=d$. Moreover, a direct jump from a positive gap to zero occurs at rate $\Lambda_n(D_{r-})$ and can happen at most once before or at $\tau_R$. Integrating~\eqref{eq:intrinsic-gap-generator-lower-bound} up to $s\wedge\tau_R$ and using $j_n\le R$ gives
\begin{align*}
\E[s\wedge\tau_R]
&\le\frac{1}{q_*K_n(0)}\E\!\left[\int_0^{s\wedge\tau_R}Q_n(D_{r-})\,dr\right]+\gamma_n^{-1}\E\!\left[\int_0^{s\wedge\tau_R}\Lambda_n(D_{r-})\,dr\right]\\
&\le\frac{\E[D_{s\wedge\tau_R}^2]-d^2}{q_*K_n(0)}+\gamma_n^{-1}\P(D_{s\wedge\tau_R}=0)\le\frac{d(R+2j_n-d)}{q_*K_n(0)}+\gamma_n^{-1}\\
&\le C(Rd+\gamma_n^{-1}).
\end{align*}
Letting $s\to\infty$ yields $\E[\tau_R]\le C(Rd+\gamma_n^{-1})<\infty$; in particular, $\tau_R<\infty$ almost surely, and since $D_{s\wedge\tau_R}$ is bounded, $\E[D_{\tau_R}]=d$. Because $\tau_{\rm coal}\le\tau_R$ whenever $D_{\tau_R}=0$,
\begin{align*}
\P(\tau_{\rm coal}>t)
&\le\P(\tau_R>t)+\P(D_{\tau_R}\ge R)\le\frac{\E[\tau_R]}{t}+\frac{\E[D_{\tau_R}]}{R}\\
&\le\frac{C(Rd+\gamma_n^{-1})}{t}+\frac dR\le C_T\left(\frac d{\sqrt t}+\frac1{\gamma_n t}\right),
\end{align*}
which gives the claimed bound (as the probability is at most $1$). The conditional version follows from the strong Markov property and spatial homogeneity.
\end{proof}
\subsection{Three-point collision times}\label{SS.three-point-collisions}
We estimate the probability that three paths coalesce within a short time after their first collision. Let $X=(X_0,\ldots,X_{m-1})$ be order-preserving paths started at $x_0<\cdots<x_{m-1}$. On $\T$ we take
\[
x_{m-1}<x_0+2\pi,\qquad X_0(t)\le\cdots\le X_{m-1}(t)\le X_0(t)+2\pi.
\]
Once two paths coincide in $\Xi$, they stay together. Each subcollection has the same law as the paths started from the corresponding initial positions alone. Let $B_i$ be independent Brownian motions of variance rate $\sigma^2$ started at $x_i$. Set $W_0=B_0$ and, recursively, let $W_i$ follow $B_i$ until it reaches $W_{i-1}$ or, on $\T$, $W_0+2\pi$, and then follow that path. This yields coalescing Brownian motions; see~\cite[Section~3]{KL24} and~\cite{NT15}. For $Z\in\{X,W\}$, $p\ne q$, and $a\ge0$, define
\[
\eta_{pq}^Z(a):=\inf\{t\ge0:d_\Xi(Z_p(t),Z_q(t))\le a\},\qquad \tau_{pq}^Z:=\eta_{pq}^Z(0),
\]
and for any triple $p<q<r$, set
\[
\tau_1^Z:=\min\{\tau_{pq}^Z,\tau_{pr}^Z,\tau_{qr}^Z\},\qquad \tau_2^Z:=\max\{\tau_{pq}^Z,\tau_{pr}^Z,\tau_{qr}^Z\}.
\]
With $\zeta_i^X(L)$ as in~\eqref{eq:ranked-original-removal}, let
\begin{equation*}
\mathcal A_m(T;L,M):=\left\{\max_{i<m}\sup_{t\le T\wedge\zeta_i^X(L)}|X_i(t)-B_i(t)|\le M\right\}.
\end{equation*}
For $T,h>0$, assume that for $k\in\{3,m\}$ the $k$ paths can be coupled with independent Brownian motions so that
\[
\P(\mathcal A_k(T+h;L,M)^c)\le a_k,
\]
uniformly in the initial positions. Assume~\eqref{eq:original-fourth-moment} and, for $a,h>0$, let $q(a,h)$ satisfy
\[
\P\!\left\{d_\Xi(X_p(\tau+h),X_q(\tau+h))>0\mid\mathcal F_\tau\right\}\le q(a,h)\quad\text{on }\{d_\Xi(X_p(\tau),X_q(\tau))\le a\},
\]
for every pair and every finite $\mathcal F_t$-stopping time $\tau$. Proposition~\ref{prop:brownian-approximation} gives a choice of $a_k$, and Lemma~\ref{lem:intrinsic-one-gap-estimates} gives a choice of $q(a,h)$ for $a\le1$ and $j_n^2\le h\le T$, under their respective assumptions. We now use these estimates to control the time between the two coalescences.
\begin{lemma}\label{lem:original-triple}
Consider three paths with initial adjacent gaps (including cyclic gaps on $\T$) at least $\delta>0$. Suppose $T,h>0$ and $0<L\le M\le u$, with $L<\pi$ on $\T$. Then
\begin{equation}\label{eq:original-triple-bound}
\P\{\tau_1^X\le T+h,\ \tau_2^X-\tau_1^X\le3h\}\le a_3+q(L,h)+C\frac{h^2+j_n^2h}{u^4}+C\frac{u+M}{\delta}.
\end{equation}
For every $p\in(0,1/2)$,
\begin{equation}\label{eq:brownian-triple-bound}
\P(\tau_2^W-\tau_1^W\le3h)\le C_p(h/\delta^2)^p,\qquad 0<h\le c\delta^2.
\end{equation}
\end{lemma}
\begin{proof}
Relabel the three paths as $0,1,2$ and, for $M\ge0$, define
\[
Y_1=B_1-B_0+3M,\qquad Y_2=B_2-B_1+3M,
\]
along with $Y_3=B_0+2\pi-B_2+3M$ on $\T$. Set $\tau_0:=\inf\{s\ge0:\min_i Y_i(s)=0\}$. Each pair $(Y_i,Y_j)$ ($i<j$) has generator $\mathcal L=\sigma^2(\partial_{xx}+\partial_{yy}-\partial_{xy})$, as both coordinates have variance rate $2\sigma^2$ and their covariance rate is $-\sigma^2$. On $(0,\infty)^2$, the function
\[
H(x,y):=\frac{x+y}{x^2+xy+y^2}
\]
satisfies $\mathcal LH=0$ and $(x+y)^{-1}\le H(x,y)\le \frac{4}{3}(x+y)^{-1}$. Now take $i<j$ and $0<r<Y_i(0)+Y_j(0)$, and let $\tau_r:=\inf\{s\ge0:Y_i(s)+Y_j(s)\le r\}$. Applying the optional stopping theorem at $\tau_r\wedge\tau_0\wedge t$ (noting that $H(Y_i,Y_j)\le 4/(3r)$ up to $\tau_r\wedge\tau_0$), we get
\[
\P(\tau_r\le\tau_0\wedge t)\le rH(Y_i(0),Y_j(0))\le Cr/\delta.
\]
Letting $t\to\infty$ and summing over the pairs, we obtain
\[
\P\left\{\exists s\le\tau_0:
\min_{i<j}(Y_i(s)+Y_j(s))\le r\right\}
\le Cr/\delta.
\]
This also holds when an initial sum is at most $r$, since each initial gap is at least $\delta$. To prove~\eqref{eq:original-triple-bound}, let $\tau:=\min_{0\le p<q<3}\eta_{pq}^X(L)$. On $\{\tau\le T+h\}$, choose a pair at distance at most $L$ at time $\tau$, breaking ties by index. By the coalescence estimate and~\eqref{eq:original-fourth-moment}, applied at $\tau\wedge(T+h)$,
\begin{align*}
\P\{\tau\le T+h,\ \tau_1^X>\tau+h\}
&\le q(L,h),\\
\P\!\left\{\tau\le T+h,\ \max_{i<3}\sup_{0\le s\le4h}|X_i(\tau+s)-X_i(\tau)|>u\right\}
&\le C\frac{h^2+j_n^2h}{u^4}.
\end{align*}
On $\{\tau_1^X\le T+h,\ \tau_2^X-\tau_1^X\le3h\}$, we have $\tau\le T+h$ and, outside the two events bounded above,
\[
\tau_2^X\le\tau_1^X+3h\le\tau+4h,
\qquad
\max_{i<3}|X_i(\tau_2^X)-X_i(\tau)|\le u.
\]
Since all three paths coincide in $\Xi$ at $\tau_2^X$, their positions at $\tau$ lie in an interval or arc of length at most $2u$. Hence, on $\R$,
\[
X_2(\tau)-X_0(\tau)\le2u,
\]
and on $\T$,
\[
\min\{X_2(\tau)-X_0(\tau),\
X_0(\tau)+2\pi-X_1(\tau),\
X_1(\tau)+2\pi-X_2(\tau)\}\le2u.
\]
Since $\tau\le\zeta_i^X(L)$ for every $i<3$, on $\{\tau\le T+h\}\cap\mathcal A_3(T+h;L,M)$ we have
\[
\max_{i<3}\sup_{s\le\tau}|X_i(s)-B_i(s)|\le M.
\]
By order preservation, $X_0(s)\le X_1(s)\le X_2(s)$ and, on $\T$, $X_2(s)\le X_0(s)+2\pi$. Thus $Y_i(s)\ge3M-2M=M>0$ for all $s\le\tau$, so $\tau<\tau_0$. Moreover,
\[
Y_1(\tau)+Y_2(\tau)
=B_2(\tau)-B_0(\tau)+6M
\le X_2(\tau)-X_0(\tau)+8M.
\]
On $\T$, the other two sums satisfy the corresponding cyclic bounds. Combining these inequalities with the gap bounds at $\tau$ gives
\[
\min_{i<j}\{Y_i(\tau)+Y_j(\tau)\}\le2u+8M.
\]
The bound on the sums $Y_i+Y_j$ up to $\tau_0$, with $r=2u+8M$, now gives~\eqref{eq:original-triple-bound}.

For~\eqref{eq:brownian-triple-bound}, take $M=0$ so that $\tau_0=\tau_1^W$. At time $\tau_0$, the distance between the two remaining paths is $D:=\min_{i<j}\{Y_i(\tau_0)+Y_j(\tau_0)\}$. Applying the same bound at $\tau_0$ with $r=v$ gives $\P(D\le v)\le Cv/\delta$ for $v>0$. By the strong Markov property, the difference between the positions of the two remaining paths (using ordered real representatives on $\T$) evolves as a Brownian motion with variance rate $2\sigma^2$ until it hits $0$ on $\R$ or either $0$ or $2\pi$ on $\T$. Its initial value is $D$ on $\R$ and lies in $[D,2\pi-D]$ on $\T$. Set $v=\delta(h/\delta^2)^p$ for $0<p<1/2$. On $\{D>v\}$, the initial value is at distance greater than $v$ from the boundary of the corresponding domain. The reflection principle gives
\begin{align*}
\P(\tau_2^W-\tau_1^W\le3h)
&\le\P(D\le v)+C\exp\{-cv^2/h\}\le Cv/\delta+C\exp\{-cv^2/h\}\\
&=C(h/\delta^2)^p+C\exp\{-c(\delta^2/h)^{1-2p}\}\le C_p(h/\delta^2)^p.
\end{align*}
This proves~\eqref{eq:brownian-triple-bound}.
\end{proof}

\subsection{Finite-point approximation}

We now combine the preceding estimates to control the approximation error throughout $[0,T]$.
\begin{proposition}\label{prop:comparison-bound}
Let $a_3,a_m$ and $q$ be as in Section~\ref{SS.three-point-collisions}. Suppose the initial adjacent gaps (including cyclic gaps on $\T$) are at least $\delta>0$ and
\[
0<L\le M\le u,\qquad 0<h\le1,
\]
with $L<\pi$ on $\T$. For every $p\in(0,1/2)$, there exists a common probability space on which $(X_i)_{i<m}$ and coalescing Brownian motions $(W_i)_{i<m}$ satisfy
\begin{equation}\label{eq:full-error-budget}
\begin{aligned}
&\P\!\left\{\max_{i<m}\sup_{t\le T}|X_i(t)-W_i(t)|>M+2u\right\}\\
&\quad\le a_m+C m^2\left\{q(7M,h)+\frac M{\sqrt h}\right\}+C m(T+1)\frac{h+j_n^2}{u^4}\\
&\qquad + C_p m^3\left\{a_3+q(L,h)+\frac{h^2+j_n^2h}{u^4}+\frac{u+M}{\delta}+\left(\frac h{\delta^2}\right)^p\right\}.
\end{aligned}
\end{equation}
\end{proposition}
\begin{proof}
For sufficiently large $C_p$, the right-hand side of~\eqref{eq:full-error-budget} is at least one unless $u\le c\delta$ and $h\le c\delta^2$, where $c>0$ is sufficiently small. Choose $X$ and the independent Brownian motions $B_i$ on a common probability space as in Section~\ref{SS.three-point-collisions}, and construct $W$ from the $B_i$. Then $\P(\mathcal A_m(T;L,M)^c)\le a_m$.
For $Z=X,W$ and $i\ge1$, let $\zeta_i^Z(a)=\min_{p<i}\eta_{pi}^Z(a)$ and set
\[
\omega_Z:=\max_{i<m}\sup_{\substack{s,t\in[0,T+h]\\|s-t|\le h}}|Z_i(t)-Z_i(s)|.
\]
Suppose that $\mathcal A_m(T;L,M)$ holds and that, for $Z=X,W$,
\begin{align*}
\eta_{pq}^Z(7M)\le T
&\ \Longrightarrow\ \tau_{pq}^Z\le\eta_{pq}^Z(7M)+h
&&\text{for every pair},\\
\tau_1^Z\le T+h
&\ \Longrightarrow\ \tau_2^Z-\tau_1^Z>3h
&&\text{for every triple},\\
\omega_Z&\le u.
\end{align*}
We first show that these conditions imply
\begin{equation}\label{eq:deterministic-result}
\max_{i<m}\sup_{t\le T}|X_i(t)-W_i(t)|\le M+2u.
\end{equation}
Following~\cite[Section~4]{KL24}, set $\theta_i:=\zeta_i^W(3M)$ and, when $\theta_i\le T$, let $I_i:=[\theta_i,\theta_i+h]$. By induction on $i$, we select disjoint intervals from $\{I_k:1\le k\le i,\ \theta_k\le T\}$ such that, on $[0,T]$, the error $|X_i-W_i|$ is at most $M$ outside these intervals and at most $M+2u$ inside them. Each selected interval contains both $\tau_{pi}^X$ and $\tau_{pi}^W$ for some $p<i$.  For $i=0$, the claim follows from $W_0=B_0$ and the approximation. Assume the claim for all labels less than $i$. At either $a=\zeta_i^X(L)$ or $a=\theta_i$, with $a\le T$, choose $p<i$ at distance at most $L$ in the former case or $3M$ in the latter. We show that $[a,a+h]$ is disjoint from every selected interval $J=[s,s+h]$ for $p$. Let $Z$ be the collection of paths defining $a$. By the induction hypothesis for $p$, choose $r<p$ such that $J$ contains both $\tau_{rp}^X$ and $\tau_{rp}^W$. The definition of $a$ and the pair condition then give
\[
\tau_{rp}^Z\in[s,s+h],\qquad
a\le\tau_{pi}^Z\le\eta_{pi}^Z(7M)+h\le a+h.
\]
Since $r<i$, we also have $a\le\tau_{ri}^Z$. Thus the three paths are distinct before $\min(a,s)$ and have coalesced by $\max(a,s)+h$. If the intervals intersect, then
\[
\tau_1^Z\le T+h,\qquad
\tau_2^Z-\tau_1^Z\le |a-s|+h\le2h,
\]
contrary to the three-point condition. In particular, $|X_p(a)-W_p(a)|\le M$. If $a=\zeta_i^X(L)\le T$ and $W_i$ has not yet coalesced with a path of smaller label, then $W_i(a)=B_i(a)$ and
\[
d_\Xi(W_i(a),W_p(a))\le d_\Xi(X_i(a),X_p(a))+2M\le L+2M\le3M.
\]
Thus $\theta_i\le a$, including the case where $W_i$ has already coalesced with such a path. If $\theta_i>T$, we already have $|X_i-W_i|\le M$ on $[0,T]$. For $\theta_i\le T$, we have
\begin{equation}\label{eq:central-time-sandwich}
\theta_i\le\zeta_i^X(L)\wedge\zeta_i^W(0).
\end{equation}
Choose $p<i$ such that $d_\Xi(W_i(\theta_i),W_p(\theta_i))\le3M$. By~\eqref{eq:central-time-sandwich} and the preceding estimate for $p$,
\[
d_\Xi(X_i(\theta_i),X_p(\theta_i))\le3M+2M=5M.
\]
Since $\eta_{pi}^Z(7M)\le\theta_i$ for $Z=X,W$, \eqref{eq:central-time-sandwich} and the pair condition give $\theta_i\le\tau_{pi}^Z\le\eta_{pi}^Z(7M)+h\le\theta_i+h$. On $\T$, choose $k\in\Z$ such that $|W_i(\theta_i)-W_p(\theta_i)-2\pi k|\le3M$. Since $|X_q(\theta_i)-W_q(\theta_i)|\le M$ for $q=i,p$, we have $|Z_i(\theta_i)-Z_p(\theta_i)-2\pi k|\le5M$ for $Z=X,W$. Using $\delta\le\pi$ on $\T$ when $m\ge2$, we obtain
\begin{align*}
|Z_i(\tau_{pi}^Z)-Z_p(\tau_{pi}^Z)-2\pi k|&\le |Z_i(\theta_i)-Z_p(\theta_i)-2\pi k|
+\sum_{q\in\{i,p\}}|Z_q(\tau_{pi}^Z)-Z_q(\theta_i)|\\
&\le5M+2u\le7c\delta<2\pi.
\end{align*}
Since $Z_i(\tau_{pi}^Z)-Z_p(\tau_{pi}^Z)\in2\pi\Z$, we obtain $Z_i(\tau_{pi}^Z)-Z_p(\tau_{pi}^Z)=2\pi k$. After the meeting, $Z_i-Z_p$ takes values in $2\pi\Z$ and its jumps have size at most $2\omega_Z\le2u<2\pi$. Hence $Z_i(t)-Z_p(t)=2\pi k$ for $\tau_{pi}^Z\le t\le T$. On $\R$, we have $Z_i(t)=Z_p(t)$ for $\tau_{pi}^Z\le t\le T$. In both cases,
\[
X_i(t)-W_i(t)=X_p(t)-W_p(t),\qquad \theta_i+h\le t\le T.
\]
By~\eqref{eq:central-time-sandwich}, the error is at most $M$ up to $\theta_i$. For $t\in I_i\cap[0,T]$,
\begin{align*}
|X_i(t)-W_i(t)|\le |X_i(\theta_i)-W_i(\theta_i)|+|X_i(t)-X_i(\theta_i)|+|W_i(t)-W_i(\theta_i)|\le M+2u.
\end{align*}
Since $I_i$ is disjoint from the selected intervals for $p$, we select $I_i$ and those intervals for $p$ lying after it. For each such interval $J$, choose $r<p$ as above. Then $\tau_{ri}^Z=\tau_{rp}^Z$ for $Z=X,W$, since the paths with labels $i$ and $p$ have already coalesced. The bounds for $p$ now give those for $i$, completing the induction and proving~\eqref{eq:deterministic-result}.
It remains to bound the probability that any of the above conditions fails. For $p<q$, apply the conditional coalescence bound at $\eta_{pq}^X(7M)\wedge T$ and the strong Markov property and reflection principle at $\eta_{pq}^W(7M)\wedge T$. By a union bound,
\[
\sum_{Z=X,W}\P\!\left\{\exists\,p<q:\eta_{pq}^Z(7M)\le T,\
\tau_{pq}^Z>\eta_{pq}^Z(7M)+h\right\}
\le Cm^2\left\{q(7M,h)+\frac M{\sqrt h}\right\}.
\]
Any two times in $[0,T+h]$ at distance at most $h$ belong to some interval $[kh,(k+2)h]$. Hence
\[
\omega_Z\le2\max_{\substack{i<m\\0\le kh\le T+h}}
\sup_{0\le s\le2h}|Z_i(kh+s)-Z_i(kh)|.
\]
There are at most $C(T+1)/h$ such intervals. By~\eqref{eq:original-fourth-moment} and the corresponding Brownian fourth-moment bound, we have
\[
\P(\omega_X>u)+\P(\omega_W>u)\le Cm\frac{T+1}{h}\frac{h^2+j_n^2h}{u^4}=Cm(T+1)\frac{h+j_n^2}{u^4}.
\]
The joint law of any three paths of $X$ is unchanged when the other paths are removed, and the same holds for $W$. Since there are at most $m^3$ triples, Lemma~\ref{lem:original-triple} gives
\begin{align*}
&\sum_{Z=X,W}\P\!\left\{\exists\,\text{triple}:
\tau_1^Z\le T+h,\ \tau_2^Z-\tau_1^Z\le3h\right\}\\
&\quad\le C_pm^3\left\{a_3+q(L,h)+\frac{h^2+j_n^2h}{u^4}+\frac{u+M}{\delta}+\left(\frac h{\delta^2}\right)^p\right\}.
\end{align*}
Together with $\P(\mathcal A_m(T;L,M)^c)\le a_m$ and~\eqref{eq:deterministic-result}, these bounds give~\eqref{eq:full-error-budget}.
\end{proof}

\section{Proof of Theorem \ref{thm:main-ldf-rate}}\label{S.maps}

In this section, we establish the convergence rates for the fixed-time maps of localized disturbance flows and their generalized inverses using the preceding finite-point estimates.
For a proper nondecreasing map $f:\R\to\R$, that is, $f(x)\to\pm\infty$ as $x\to\pm\infty$, we use the right-continuous generalized inverse
\[
f^\leftarrow(y):=\inf\{x\in\R:f(x)>y\}.
\]
The fixed-time maps on $\T$ are proper by periodicity. On $\R$, by~\eqref{eq:original-poisson-paths} and Chebyshev's inequality, for each sign and $k\ge1$,
\[
\P\left\{|\Phi^n_{0,T}(\pm k)\mp k|>k/2\right\}\le\frac{4K_n(0)T}{k^2}.
\]
By the Borel--Cantelli lemma and monotonicity, the fixed-time maps are almost surely proper. The same argument applies to the coalescing Brownian flow. The following lemma uses values on a finite grid to compare the maps and their generalized inverses in L\'evy distance after truncation.
\begin{lemma}\label{lem:inverse-from-finite-grid}
Let $f,g$ be proper nondecreasing right-continuous maps and let $R,\delta,\eta>0$. Suppose there are points $x_0<\cdots<x_k$ such that
\[
x_0\le-R,\qquad x_k\ge R,\qquad \max_{i<k}(x_{i+1}-x_i)\le\delta,\qquad \max_{i\le k}|f(x_i)-g(x_i)|\le\eta.
\]
Then their generalized inverses satisfy
\begin{equation}\label{eq:inverse-grid-map-distance}
\widetilde d(\chi_R\circ f^\leftarrow,\chi_R\circ g^\leftarrow)\le\delta\vee\eta.
\end{equation}
If, in addition,
\begin{equation}\label{eq:forward-grid-endpoints}
f(x_0)\vee g(x_0)\le-R,\qquad f(x_k)\wedge g(x_k)\ge R,
\end{equation}
then
\begin{equation}\label{eq:forward-grid-map-distance}
\widetilde d(\chi_R\circ f,\chi_R\circ g)\le\delta\vee\eta.
\end{equation}
\end{lemma}
\begin{proof}
By the definition of the generalized inverse and $|f(x_i)-g(x_i)|\le\eta$,
\begin{align*}
x_i>f^\leftarrow(y+\eta)&\ \Longrightarrow\ g(x_i)>y\ \Longrightarrow\ g^\leftarrow(y)\le x_i,\\
x_i<f^\leftarrow(y-\eta)&\ \Longrightarrow\ g(x_i)\le y\ \Longrightarrow\ g^\leftarrow(y)\ge x_i.
\end{align*}
If $f^\leftarrow(y+\eta)<x_k$, let $j$ be the smallest index with $x_j>f^\leftarrow(y+\eta)$. Then $g^\leftarrow(y)\le x_j$. Since either $x_j=x_0\le-R$ or $x_j\le f^\leftarrow(y+\eta)+\delta$,
\[
\chi_R(g^\leftarrow(y))\le\chi_R(x_j)
\le\chi_R(f^\leftarrow(y+\eta))+\delta.
\]
The same bound holds for $f^\leftarrow(y+\eta)\ge x_k$, since $\chi_R(f^\leftarrow(y+\eta))=R$. Similarly, we obtain the lower bound, so
\[
\chi_R(f^\leftarrow(y-\eta))-\delta
\le\chi_R(g^\leftarrow(y))
\le\chi_R(f^\leftarrow(y+\eta))+\delta,
\]
which gives~\eqref{eq:inverse-grid-map-distance}.
For $x_i\le x\le x_{i+1}$, by monotonicity,
\[
f(x-\delta)-\eta\le f(x_i)-\eta\le g(x)
\le f(x_{i+1})+\eta\le f(x+\delta)+\eta.
\]
Since $\chi_R$ is nondecreasing and $1$-Lipschitz,
\[
\chi_R(f(x-\delta))-\eta\le\chi_R(g(x))
\le\chi_R(f(x+\delta))+\eta.
\]
By~\eqref{eq:forward-grid-endpoints} and monotonicity, these bounds also hold for $x<x_0$ and $x>x_k$. This proves~\eqref{eq:forward-grid-map-distance}.
\end{proof}
\begin{proof}[Proof of Theorem~\ref{thm:main-ldf-rate}]
Fix $\alpha\in(0,1/32)$ and set $r=1/32$. With $\varepsilon_n$ as in~\eqref{eq:intrinsic-total-error}, choose
\begin{equation}\label{eq:main-parameter-choice}
e=\varepsilon_n^{14r},\quad L=\varepsilon_n^{15r},\quad M=2e,\quad h=\varepsilon_n^{22r},\quad u=\varepsilon_n^{5r},\quad \delta=\varepsilon_n^\alpha.
\end{equation}
For sufficiently large $n$,
\[
L\ge2\ell_n,\qquad h\ge j_n^2,\qquad L\le M\le u=o(\delta),\qquad h=o(\delta^2).
\]
By the definition of $\varepsilon_n$, we have $j_n\le\varepsilon_n$, $v_n=|\sqrt{K_n(0)}-\sigma|\le C\varepsilon_n$ and $\gamma_n^{-1}\le\varepsilon_n^2$. Since
\[
j_n\log\left(\mathrm e+\frac{(T+1)K_n(0)}{j_n^2}\right)\le C_T\varepsilon_n\log(1/\varepsilon_n)=o(e),
\]
\eqref{eq:kmt-threshold} holds for horizons up to $T+1$, and both exponential factors in~\eqref{eq:active-brownian-approximation} are $O_T(\varepsilon_n^{4r})$. By~\eqref{eq:localization-consequence}, $\kappa_n(L)\le C\varepsilon_n$. For $a_k$ and $q$ as in Section~\ref{SS.three-point-collisions}, Proposition~\ref{prop:brownian-approximation} and Lemma~\ref{lem:intrinsic-one-gap-estimates} give
\begin{equation}\label{eq:main-active-error}
a_k\le C_Tk^2\varepsilon_n^{1-28r}
=C_Tk^2\varepsilon_n^{4r},\ k=m,3,
\quad
q(a,h)\le C_T\left(\frac a{\sqrt h}+\frac{\varepsilon_n^2}{h}\right),
\ 0<a\le1,
\end{equation}
uniformly over the starting positions and for horizons up to $T+1$. These bounds and~\eqref{eq:original-fourth-moment} allow us to apply Proposition~\ref{prop:comparison-bound} with $p=1/4$ and initial adjacent gaps (including cyclic gaps on $\T$) at least $\delta/2$. By~\eqref{eq:main-parameter-choice},
\begin{align*}
q(7M,h)+\frac{M}{\sqrt h}
&\le C_T\varepsilon_n^{3r},&
q(L,h)&\le C_T\varepsilon_n^{4r},&
\frac{h+j_n^2}{u^4}&\le C\varepsilon_n^{2r},\\
\frac{h^2+j_n^2h}{u^4}
&\le C\varepsilon_n^{24r},&
\frac{u+M}{\delta/2}&\le C\varepsilon_n^{5r-\alpha},&
\left(\frac{h}{(\delta/2)^2}\right)^{1/4}
&\le C\varepsilon_n^{(11r-\alpha)/2}.
\end{align*}
Since $\alpha<r$, combining these with~\eqref{eq:main-active-error} and~\eqref{eq:full-error-budget}, for $m\le C\delta^{-1}\log(1/\varepsilon_n)$ with fixed $C$, we obtain
\begin{equation}\label{eq:main-finite-system-consequence}
\begin{aligned}
\P\left\{\max_{i<m}\sup_{t\le T}|X_i(t)-W_i(t)|>M+2u\right\}&\le C_T\left(m\varepsilon_n^{2r}+m^2\varepsilon_n^{3r}+m^3\varepsilon_n^{4r}\right)\\
&\le C_T\varepsilon_n^{2r-\alpha}\log^3(1/\varepsilon_n)\le C_{T,\alpha}\varepsilon_n^r.
\end{aligned}
\end{equation}
Here the constants can depend on the fixed constant in the bound on $m$.

We now use the finite-grid argument of~\cite[Section~4]{KL24}. Set $R=\lceil4\log(1/\varepsilon_n)\rceil$. On $\T$, take $m=\lceil2\pi/\delta\rceil$ and $x_i=2\pi i/m$. On $\R$, take $m=1+\lceil4R/\delta\rceil$ and $x_i=-2R+4Ri/(m-1)$, $0\le i<m$. In both cases, the spacing lies in $[\delta/2,\delta]$ and $m\le C\delta^{-1}\log(1/\varepsilon_n)$. By conditioning on the values at the $x_i$, we can construct maps $f,g$ on an extension of the probability space in~\eqref{eq:main-finite-system-consequence} such that $f\overset{d}{=}\Phi^n_{0,T},\  g\overset{d}{=}\Phi^{\Xi,\sigma}_{0,T},$ and almost surely,
\[
f(x_i)=X_i(T),\qquad g(x_i)=W_i(T),\qquad 0\le i<m.
\]
The conditional laws exist since proper nondecreasing right-continuous maps, identified with their values on $\mathbb Q$, form a Borel subset of $\R^{\mathbb Q}$, and $f(x)=\inf_{q\in\mathbb Q,\,q>x}f(q)$. By~\eqref{eq:main-finite-system-consequence},
\[
\P\left\{\max_{i<m}|f(x_i)-g(x_i)|>M+2u\right\}\le C_{T,\alpha}\varepsilon_n^r.
\]
On $\T$, for every $k\in\Z$, $f(x_i+2\pi k)-g(x_i+2\pi k)=f(x_i)-g(x_i)$. Since $f$ and $g$ are proper, we can take all such points between two endpoints $a\le-R$ and $b\ge R$ chosen to satisfy~\eqref{eq:forward-grid-endpoints}. On $\R$, since $g(\pm2R)$ are Gaussian with means $\pm2R$ and variance $\sigma^2T$,
\[
\P\{g(-2R)>-R-1\text{ or }g(2R)<R+1\} \le4\exp\{-(R-1)^2/(2\sigma^2T)\}.
\]
Outside this event, if $\max_{i<m}|f(x_i)-g(x_i)|\le M+2u<1$, then~\eqref{eq:forward-grid-endpoints} holds. Thus in both cases, outside an event of probability at most $C_{T,\alpha}\varepsilon_n^r+4\exp\{-(R-1)^2/(2\sigma^2T)\}$, Lemma~\ref{lem:inverse-from-finite-grid} gives, for every $1\le B\le R$,
\[
\max\left\{\widetilde d(\chi_B\circ f,\chi_B\circ g),\ \widetilde d(\chi_B\circ f^\leftarrow,\chi_B\circ g^\leftarrow)\right\}\le\delta\vee(M+2u)=\delta.
\]
Using~\eqref{eq:generalized-levy-map-metric}, $d\le1$ and $\sum_{B>R}2^{-B}=2^{-R}$, we conclude that
\begin{align*}
\E\!\left[d(f,g)+d(f^\leftarrow,g^\leftarrow)\right]\le2\delta+2^{1-R}+C_{T,\alpha}\varepsilon_n^r+8\exp\{-(R-1)^2/(2\sigma^2T)\}\le C_{T,\alpha}\varepsilon_n^\alpha.
\end{align*}
\end{proof}

\section{Proof of Theorem \ref{thm:hl-map-rate}}\label{S.HL-application}

In this section, we establish the convergence rates for the harmonic measure flows in~\eqref{eq:rescaled-boundary-transition}, with limiting variance rates given by~\eqref{growth-rates-variance}, by applying the preceding estimates to their generalized inverses. The Root maps $R^{\mathcal A,N}_{u,v}$ in~\cite[Section~4.2]{CLPZ26}, before interpolation, are continuous and satisfy $R^{\mathcal A,N}_{u,w}=R^{\mathcal A,N}_{u,v}\circ R^{\mathcal A,N}_{v,w}$ for all $u\le v\le w$ almost surely. For SHL$(0)$, we use $(R^{\mathcal S,N}_{u,v})^\leftarrow$ as the version of $\mathrm{HM}^{\mathcal S,N}_{u,v}$ for each fixed $u$, as in~\cite[Proposition~4.7 and Appendix~A.2]{CLPZ26}. Reversing time on $[0,T]$ gives a disturbance flow $\Phi^N$ satisfying, for each fixed $0\le s\le t\le T$,
\[
\Phi^N_{s,t}=R^{\mathcal A,N}_{T-t,T-s}\qquad\text{a.s.}
\]
After time reversal, we use the Poisson points in $(s,t]$ to obtain c\`adl\`ag paths and extend the Poisson measure beyond $T$ independently with the same intensity. On $\R$, the construction and martingale identities follow from~\cite[Proposition~4.7 and Appendix~A.2]{CLPZ26}.

For $\mathcal A\in\{\mathcal S,\mathcal C\}$, the rescaled slit maps and Poisson intensities are
\[
g_N(x)=\begin{cases}
N^{-1}\rea S_0^\lambda(Nx),&\mathcal A=\mathcal S,\\
N^{-1}\rea C_0^{N,\lambda}(Nx),&\mathcal A=\mathcal C,
\end{cases}
\qquad
\rho_N=\begin{cases}
N^3,&\mathcal A=\mathcal S,\\
2\pi N^3,&\mathcal A=\mathcal C.
\end{cases}
\]
Here we use the lift of $C^{N,\lambda}$ with $C^{N,\lambda}(0)=\mathrm i\lambda$. The corresponding boundary deviation is $\Delta_N(x)=g_N(x)-x$, as in Section~\ref{SS.setting}. Rescaling time and space gives the intensity $N^3\,dt\,dx$, with $dx=2\pi\mu_\T(dx)$ on $\T$.  By~\cite[Lemma~4.6 and Appendix~A.1]{CLPZ26}, the drift is zero and, uniformly for $\lambda$ in a compact set $\mathcal K\Subset(0,\infty)$,
\begin{equation*}
j_N\le C_{\mathcal K}N^{-1},\qquad K_N(0)=\frac{4\lambda^3}{3}+O_{\mathcal K}(N^{-1}).
\end{equation*}
Changing variables $y=Nx$ in~\eqref{eq:poisson-tail-definitions} and using~\cite[Lemma~5.1, equation~(5.2)]{CLPZ26} gives
\begin{equation*}
V_N(r)=\begin{cases}
\displaystyle\int_{|y|\ge Nr}|\rea S_0^\lambda(y)-y|^2\,dy,&\mathcal A=\mathcal S,\\[2mm]
\displaystyle\int_{d_{\T_N}(y,0)\ge Nr}|\rea C_0^{N,\lambda}(y)-y|^2\,dy,&\mathcal A=\mathcal C
\end{cases}
\le\frac{C_{\mathcal K}}{1+Nr}.
\end{equation*}
By~\cite[Lemma~5.4]{CLPZ26} and the strong Markov property, the reversed flow satisfies the conditional coalescence estimate of Section~\ref{SS.three-point-collisions} at every finite stopping time with
\begin{equation}\label{eq:hl-pair-input}
q(a,h)\le C_T\left(1\wedge\frac a{\sqrt h}\right)+C_Te^{-cN^2h}
\le C_T\left(\frac a{\sqrt h}+\frac{N^{-2}}h\right),\qquad 0<h\le1.
\end{equation}

For $\mathcal A=\mathcal H$, set $\lambda_N=N\log(1+\eta/N)=\eta+O_{\mathcal K}(N^{-1})$ for $\eta\in\mathcal K$. By~\cite[Remark~4.2]{CLPZ26}, the disturbance flow for $\mathcal H$ is obtained from that for $\mathcal C$ at slit height $\lambda_N$ by the changes $x\mapsto-x$ and $t\mapsto t/(2\pi)$. The drift remains zero, $\rho_N^{\mathcal H}=N^3$, and
\[
K_N^{\mathcal H}(0)=\frac{K_N^{\mathcal C}(0)}{2\pi}
=\frac{2\eta^3}{3\pi}+O_{\mathcal K}(N^{-1}).
\]
The preceding estimates for $j_N$ and $V_N$, as well as~\eqref{eq:hl-pair-input}, also hold for $\mathcal H$ with a change of constants.
\begin{proof}[Proof of Theorem~\ref{thm:hl-map-rate}]
Fix $\alpha\in(0,1/47)$ and set $r=1/47$. For each model, choose $e,L,M,h,u,\delta$ as in~\eqref{eq:main-parameter-choice}, with $N^{-1}$ in place of $\varepsilon_n$. The estimates above give $j_N+v_N\le C_{\mathcal K}N^{-1}$, where $v_N=|\sqrt{K_N(0)}-\sigma_{\mathcal A}|$. Hence~\eqref{eq:kmt-threshold} holds with $T+1$ in place of $T$, and both exponential factors in~\eqref{eq:active-brownian-approximation} are $O_T(N^{-4r})$. By Proposition~\ref{prop:brownian-approximation},
\begin{align*}
a_k&\le C_Tk\Big(N^{-4r}+\frac{V_N(L/3)}{e^2}\Big)\le C_Tk\Big(N^{-4r}+\frac{1}{NLe^2}\Big)=C_Tk\left(N^{-4r}+N^{-1+43r}\right)
\le C_TkN^{-4r},
\end{align*}
where $k=m,3$. By~\eqref{eq:original-fourth-moment} and~\eqref{eq:hl-pair-input}, we can apply Proposition~\ref{prop:comparison-bound} with $p=1/4$ and initial adjacent gaps at least $\delta/2$ (including cyclic gaps on $\T$). The terms involving $a_m,a_3$ in~\eqref{eq:full-error-budget} are bounded by $C_T(m+m^3)N^{-4r}$. The other terms are bounded as in the proof of~\eqref{eq:main-finite-system-consequence}, with $r=1/47$ and $N^{-1}$ in place of $\varepsilon_n$. Thus, for $m\le CN^\alpha\log N$,
\begin{align*}
\P\left\{\max_{i<m}\sup_{t\le T}|X_i(t)-W_i(t)|>M+2u\right\}
&\le C_T\left(mN^{-2r}+m^2N^{-3r}+m^3N^{-4r}\right)\\
&\le C_TN^{-(2r-\alpha)}\log^3N\le C_{T,\alpha}N^{-r}.
\end{align*}
Applying the inverse estimate~\eqref{eq:inverse-grid-map-distance} in the finite-grid argument of Section~\ref{S.maps}, with $R=\lceil4\log N\rceil$ and $\Phi^N_{0,T}=R^{\mathcal A,N}_{0,T}$, we obtain a common probability space on which $R^{\mathcal A,N}_{0,T}$ and a coalescing Brownian map $G$ on $\Xi_{\mathcal A}$ over time $T$ with variance rate $\sigma_{\mathcal A}^2$ satisfy
\[
\E\!\left[d\!\left((R^{\mathcal A,N}_{0,T})^\leftarrow,G^\leftarrow\right)\right]\le C_{T,\mathcal A,\alpha}N^{-\alpha}.
\]
By~\cite[Section~4.2 and Proposition~4.7]{CLPZ26} and~\cite[Section~7]{NT15}, $(R^{\mathcal A,N}_{0,T})^\leftarrow=\mathrm{HM}^{\mathcal A,N}_{0,T}$ and $G^\leftarrow\overset{d}{=}\Phi^{\Xi_{\mathcal A},\sigma_{\mathcal A}}_{0,T}$. This gives~\eqref{eq:hl-map-rate}.
\end{proof}

\section{Proof of Theorem \ref{thm:fingers}}\label{S.fingers}

In this section, we jointly approximate finitely many fingers by coalescing Brownian graphs in Hausdorff distance. We use the coordinates, growth rates and distances of Section~\ref{SS.HL-results} and the Root maps of Section~\ref{S.HL-application}. Fix $T>0$ and $\mathcal A\in\{\mathcal H,\mathcal S,\mathcal C\}$. For a terminal point $(t,x)\in[0,T]\times\Xi_{\mathcal A}$, define
\[
Y(s):=(R_{s,t}^{\mathcal A,N}(x),v_{\mathcal A}s),\qquad 0\le s\le t.
\]
We first estimate the Hausdorff distance between $\mathscr F_{t,x}^{\mathcal A,N}$ and $\overline{Y([0,t])}$.
\begin{lemma}\label{lem:finger-geometry}
For every $\varepsilon>0$, there exists $C_\varepsilon>0$ such that, for all sufficiently large $N$,
\[
\P\!\left\{d_{\rm H}\!\left(\mathscr F^{\mathcal A,N}_{t,x},\overline{Y([0,t])}\right)>C_\varepsilon N^{-1}\log N\right\}\le\varepsilon,
\]
uniformly over $(t,x)$.
\end{lemma}
\begin{proof}
For $\mathcal A\in\{\mathcal S,\mathcal C\}$, let $A_r=\mathcal S_r^\lambda$ or $\mathcal C_r^{N,\lambda}$, respectively, and set $U(r)=NR^{\mathcal A,N}_{r/N^2,t}(x)$. By~\cite[Lemma~4.8]{CLPZ26}, using the Root before interpolation,
\[
\mathscr F_{t,x}^{\mathcal A,N}(r/N^2)
=\Gamma_N^{\mathcal A}(A_r(U(r))),\qquad 0\le r\le N^2t.
\]
Let $E_N=\R$ for $\mathcal A=\mathcal S$ and $E_N=\T_N$ for $\mathcal A=\mathcal C$, and define the deviation of the slit map
\[
f(z):=\begin{cases}
S^\lambda(z)-z,&\mathcal A=\mathcal S,\\
C^{N,\lambda}(z)-z,&\mathcal A=\mathcal C,
\end{cases}
\]
using the lift of $C^{N,\lambda}$ with $C^{N,\lambda}(0)=\mathrm i\lambda$. We have
\[
\int_{E_N}|\rea f(x+\mathrm iy)|^2\,dx\le\frac{C}{1+y},\qquad y\ge0.
\]
On $\R$ this follows from~\cite[Appendix~A.1]{CLPZ26}. On $\T_N$, we have $f(z)=\mathrm ia_N+\sum_{j\ge1}c_je^{\mathrm ijz/N}$, where $a_N=-N\log(1-\delta_N(\lambda)^2)=O(N^{-1})$ and $\delta_N(\lambda)=\tanh(\lambda/(2N))$. Since the boundary values of $\im f$ are nonnegative with mean $a_N$, we have $|c_j|\le2a_N$ for $j\ge1$. By Parseval's identity and~\cite[(4.12)]{CLPZ26}, for $y>0$,
\[
\int_{\T_N}|\rea f(x+\mathrm iy)|^2\,dx
=\pi N\sum_{j\ge1}|c_j|^2e^{-2jy/N}
\le C\wedge\frac{4\pi Na_N^2}{e^{2y/N}-1}
\le\frac{C}{1+y}.
\]
The bound at $y=0$ follows from~\cite[(4.12)]{CLPZ26}.

 Let $\widetilde A_r$ be the composition in reverse order. By~\cite[(4.21) and the proof of Lemma~4.9]{CLPZ26},
\[
M_r(w):=\widetilde A_r(w)-w-\mathrm iv_{\mathcal A,N}r,\qquad
v_{\mathcal A,N}=\begin{cases}
v_{\mathcal S},&\mathcal A=\mathcal S,\\
2\pi Na_N=v_{\mathcal C}+O(N^{-2}),&\mathcal A=\mathcal C,
\end{cases}
\]
is a martingale with uniformly bounded jumps. For $w\in\mathbb H$, the estimate above and~\cite[(4.12) and the proof of Lemma~4.9]{CLPZ26} give
\begin{align*}
d\langle\rea M\rangle_r
&=\int_{E_N}|\rea f(x+\mathrm i\im\widetilde A_{r-}(w))|^2\,dx\,dr
\le\frac{C\,dr}{1+\im\widetilde A_{r-}(w)},\\
d\langle\im M\rangle_r
&=\int_{E_N}|\im f(x+\mathrm i\im\widetilde A_{r-}(w))|^2\,dx\,dr
\le C\,dr.
\end{align*}
For a real martingale $Z$ with $Z_0=0$ and jumps bounded by $J$, we use
\[
\P\!\left\{\sup_{s\le b}|Z_s|>\ell,\ \langle Z\rangle_b\le v\right\}
\le2\exp\!\left\{-\frac{c\ell^2}{v+J\ell}\right\}.
\]
Take $v_*>0$ such that $v_{\mathcal A,N}\ge v_*$ for all sufficiently large $N$. Since each slit increases height, $\im\widetilde A_r(w)=\im w+v_{\mathcal A,N}r+\im M_r(w)$ is nondecreasing in $r$. Thus, for $a\ge1$,
\[
\P\{\exists s\ge a:\im\widetilde A_s(w)<v_*s/4\}
\le\sum_{j\ge0}\P\{\im\widetilde A_{2^ja}(w)<v_*2^ja/2\}
\le\sum_{j\ge0}2e^{-c2^ja}
\le Ce^{-ca}.
\]
On the complement of this event,
\[
\langle\rea M\rangle_{TN^2}
\le Ca+C\int_0^{TN^2}\frac{ds}{1+s}
\le C_T(a+\log N).
\]
Taking $a=\ell\ge1\vee\log N$, we obtain
\begin{align*}
\P\!\left\{\sup_{r\le TN^2}|\rea M_r(w)|>\ell\right\}\le Ce^{-c\ell}
+2\exp\!\left\{-\frac{c\ell^2}{C_T(\ell+\log N)+J\ell}\right\}\le C_Te^{-c_T\ell}.
\end{align*}

For fixed $r$, $A_r$ and $\widetilde A_r$ have the same law. Set $G_r(w)=A_r(w)-w-\mathrm iv_{\mathcal A,N}r$. The last estimate and~\cite[(4.25) and the proof of Lemma~4.9]{CLPZ26} give, uniformly for $r\le TN^2$,
\[
\sup_{w\in\mathbb H}\|\rea G_r(w)\|_p\le C_T(\log N+p),\quad p\ge2,
\qquad
\sup_{w\in\mathbb H}\|\im G_r(w)\|_8\le C_T\sqrt N.
\]
By the argument in~\cite[proof of (4.23)]{CLPZ26}, using the periodic Poisson kernel on $\T_N$, for $F=\rea G_r,\im G_r$ and $\epsilon>0$,
\[
\sup_{y>\epsilon}|F(x+\mathrm iy)|
\le C\mathcal M(|F(\cdot+\mathrm i\epsilon)|)(x),
\]
where $\mathcal M$ is the Hardy--Littlewood maximal operator. On both $\R$ and $\T_N$, we have $\|\mathcal M f\|_{L^p}\le C\|f\|_{L^p}$ for $p\ge2$, with $C$ independent of $p$ and, by rescaling on $\T_N$, independent of $N$. By spatial stationarity and letting $\epsilon\downarrow0$,
\[
\left\|\sup_{0\le\theta\le\lambda}|F(\xi+\mathrm i\theta)|\right\|_p
\le C\sup_{w\in\mathbb H}\|F(w)\|_p,\qquad p\ge2.
\]
Let
\[
E_r(\xi):=
\left\{\sup_{0\le\theta\le\lambda}|\rea G_r(\xi+\mathrm i\theta)|>K_T\log N\right\}
\cup
\left\{\sup_{0\le\theta\le\lambda}|\im G_r(\xi+\mathrm i\theta)|>N\right\}.
\]
Taking $p=\lceil4\log N\rceil$ and $K_T$ sufficiently large, Markov's inequality gives
\[
\P(E_r(\xi))
\le\left(\frac{C_T(\log N+p)}{K_T\log N}\right)^p
+\left(\frac{C_T\sqrt N}{N}\right)^8
\le C_TN^{-4},
\]
uniformly for $r\le TN^2$ and $\xi\in E_N$.

We now use these bounds at integer times and on the slits forming the finger. At each integer $0\le k\le N^2t$, $U(k)$ depends only on the Poisson points in $(k,N^2t]$ and is independent of $A_k$. Hence
\[
\P\{\exists\,k\in\Z\cap[0,N^2t]:E_k(U(k))\}
\le C_TN^{-2}.
\]
If the finger passes through the slit added at $(r,\xi)$, its Root map sends $U(r)$ to $\xi$. Hence \cite[(4.9) and Appendix~A.1]{CLPZ26} gives $d_{E_N}(U(r),\xi)\le\lambda$ on $\R$ and $d_{E_N}(U(r),\xi)\le2N\arcsin\delta_N(\lambda)\le\lambda$ on $\T_N$. Define $E_{r-}(\xi)$ using $A_{r-}$ in place of $A_r$. Since $E_{r-}(\xi)$ depends only on points before $r$ and $U(r)$ only on points after $r$, adding a point at $(r,\xi)$ changes neither. By Mecke's formula and independence,
\begin{align*}
&\P\{\text{some slit }(r,\xi)\text{ on the finger satisfies }E_{r-}(\xi)\}\\
&\quad\le\int_0^{N^2t}\!\int_{E_N}\P(E_{r-}(\xi))
\,\P\{d_{E_N}(U(r),\xi)\le\lambda\}\,d\xi\,dr\\
&\quad\le C_TN^{-4}\int_0^{N^2t}
\E\!\left[\int_{E_N}\mathbf1_{\{d_{E_N}(U(r),\xi)\le\lambda\}}\,d\xi\right]dr
\le C_TN^{-2}.
\end{align*}
By Section~\ref{S.HL-application}, the c\`adl\`ag version of $U$ is a martingale in backward time (using real-valued representatives on $\T_N$), with jumps of size at most $Nj_N\le C$ and predictable quadratic variation rate $K_N(0)\le C$. Almost surely, both versions have the same oscillation on each interval $I_k=[k,(k+1)\wedge N^2t]$ since the endpoints are deterministic. Applying the martingale maximal inequality above on these intervals and summing over $k$, we have, for $\ell\ge1$,
\[
\P\!\left\{\max_{0\le k\le\lfloor N^2t\rfloor}
\sup_{r,s\in I_k}d_{E_N}(U(r),U(s))>\ell\right\}
\le C_TN^2e^{-c\ell}.
\]
Take $\ell=C_T\log N$ with $C_T$ sufficiently large. With probability at least $1-C_TN^{-2}$, $E_k(U(k))$ occurs at no integer $0\le k\le N^2t$, $E_{r-}(\xi)$ occurs for no slit $(r,\xi)$ on the finger, and
\[
\max_{0\le k\le\lfloor N^2t\rfloor}
\sup_{r,s\in I_k}d_{E_N}(U(r),U(s))
\le C_T\log N.
\]

On this event, for $0\le r\le N^2t$, let $k=\lfloor r\rfloor$. Since $\mathscr F_{t,x}^{\mathcal A,N}(k/N^2)$ belongs to the finger and $N^2t|v_{\mathcal A,N}-v_{\mathcal A}|=O_T(1)$,
\begin{align*}
&d_\times\!\left(Y(r/N^2),\mathscr F_{t,x}^{\mathcal A,N}(k/N^2)\right)\\
&\ \le\frac{d_{E_N}(U(r),U(k))+|\rea G_k(U(k))|}{N}
\vee\frac{|\im G_k(U(k))|+|v_{\mathcal A}r-v_{\mathcal A,N}k|}{N^2}\le\frac{C_T\log N}{N}.
\end{align*}
Conversely, for each slit $(r,\xi)$ on the finger, $E_{r-}(\xi)^c$ and $d_{E_N}(U(r),\xi)\le\lambda$ give
\begin{align*}
\sup_{0\le\theta\le\lambda}
d_\times\!\left(\Gamma_N^{\mathcal A}(A_{r-}(\xi+\mathrm i\theta)),Y(r/N^2)\right)\le\frac{K_T\log N+\lambda}{N}
\vee\frac{N+\lambda+N^2t|v_{\mathcal A,N}-v_{\mathcal A}|}{N^2}
\le\frac{C_T\log N}{N}.
\end{align*}
The initial point of the finger is $Y(0)$, and the bounds remain valid on taking closures. This proves the estimate for $\mathcal A\in\{\mathcal S,\mathcal C\}$, uniformly in $(t,x)$.

For HL$(0)$, use the changes of coordinates and time in Section~\ref{S.HL-application} with $\lambda_N=N\log(1+\eta/N)$. Since the preceding estimates are uniform for $\lambda$ near $\eta$ and
\[
\sup_{s\le T}\left|\frac{v_{\mathcal C,N}(\lambda_N)s}{2\pi}-v_{\mathcal H}s\right|=O_T(N^{-1}),
\]
the same bound holds for $\mathcal A=\mathcal H$.
\end{proof}

By Lemma~\ref{lem:finger-geometry}, it remains to approximate the backward Root paths jointly. Fix $m\ge1$ and deterministic terminal points $(t_i,x_i)\in[0,T]\times\Xi_{\mathcal A}$, $1\le i\le m$. Let $(W_i)_{i=1}^m$ denote backward coalescing Brownian motions of variance rate $\sigma_{\mathcal A}^2$ from these points.
\begin{lemma}\label{lem:finger-root-paths}
We can construct $(W_i)_{i=1}^m$ and the corresponding HL(0) processes for all $N$ on a common probability space such that, for every $\varepsilon>0$,
\[
\P\!\left\{\max_{1\le i\le m}\sup_{0\le s\le t_i}
 d_{\Xi_{\mathcal A}}\!\left(R_{s,t_i}^{\mathcal A,N}(x_i),W_i(s)\right)>C_\varepsilon N^{-1/2}\right\}\le\varepsilon
\]
for some $C_\varepsilon>0$ and all sufficiently large $N$, uniformly over the deterministic terminal points $(t_i,x_i)$.
\end{lemma}
\begin{proof}
Relabel the terminal points as $(t_i,x_i)_{0\le i<m}$ so that $s_i:=T-t_i$ satisfy $s_0\le\cdots\le s_{m-1}$. Let $X_i(u)$ be the right-continuous version of $R_{T-u,t_i}^{\mathcal A,N}(x_i)$ for $s_i\le u\le T$, as in Section~\ref{S.HL-application}. Set $d_{ik}^Z(u):=d_\Xi(Z_i(u),Z_k(u))$, where $\Xi=\Xi_{\mathcal A}$.
For two positions $z_i,z_k$ with $d_\Xi(z_i,z_k)=d$, set $a_j:=\Delta_N(z_j-\theta)$ for $j\in\{i,k\}$. At least one of $z_i,z_k$ is at distance at least $d/2$ from $\theta$, so
\[
\rho_N\int_\Xi(a_i^2\wedge a_k^2)\,\mu_\Xi(d\theta)\le2V_N(d/2).
\]
By the Cauchy--Schwarz inequality,
\begin{align*}
|K_N(d)|
&\le\rho_N\int_\Xi|a_i a_k|\,\mu_\Xi(d\theta)\le\left(\rho_N\int_\Xi(a_i^2\wedge a_k^2)\,\mu_\Xi(d\theta)\right)^{1/2}
\left(\rho_N\int_\Xi(a_i^2\vee a_k^2)\,\mu_\Xi(d\theta)\right)^{1/2}\\
&\le2\sqrt{K_N(0)V_N(d/2)}.
\end{align*}
By Section~\ref{S.HL-application},
\[
V_N(d/2)\le\frac{C}{1+Nd},\qquad j_N=O(N^{-1}),\qquad K_N(0)\to\sigma_{\mathcal A}^2>0.
\]
Taking $L=c_0/N$ with $c_0$ sufficiently large, we have $2j_N\le L/2$ and, by~\eqref{eq:abstract-Q-covariance-identity},
\[
Q_N(d)=2\{K_N(0)-K_N(d)\}\ge c,\qquad L\le d\le1.
\]

Let $\zeta_i=\inf\{u\ge s_i:\min_{k<i}d_{ik}^X(u)\le L\}$ for $i\ge1$ and $\zeta_0=\infty$. Use the construction of Section~\ref{SS.poisson-decoupling} with $I(u)=\{i:s_i<u\le\zeta_i\}$ and $a_j(u,\theta)=\Delta_N(X_j(u-)-\theta)$ for $u>s_j$. If $I(u)\ne\varnothing$, only the smallest index maximizing $|a_j|$ over $I(u)$ has $H_j=1$. Otherwise all $H_j=0$. With the integrals defining $L_i$ starting at $s_i$, the proof of Proposition~\ref{prop:poisson-refilling} gives independent L\'evy processes $L_i(s_i+\cdot)$ with $L_i(s_i)=0$ and exponent~\eqref{eq:one-point-levy-exponent}. Using real-valued representatives on $\T$, set
\[
E_i(u)=X_i(u\wedge\zeta_i)-x_i-L_i(u\wedge\zeta_i),\qquad s_i\le u\le T.
\]
If $i\in I(u)$ and $H_i=0$, there is some $k\in I(u)\setminus\{i\}$ with $|a_i|\le|a_k|$. By~\eqref{eq:exact-refilling-bracket},
\begin{align*}
\langle E_i\rangle_T
&=2\rho_N\int_{s_i}^{T\wedge\zeta_i}\int_\Xi a_i^2(1-H_i)\,\mu_\Xi(d\theta)\,du\le2\rho_N\sum_{k\ne i}\int_{s_i\vee s_k}^T
\ind_{\{u\le\zeta_i\wedge\zeta_k\}}
\int_\Xi(a_i^2\wedge a_k^2)\,\mu_\Xi(d\theta)\,du\\
&\le C\sum_{k\ne i}\int_{s_i\vee s_k}^{T}
\frac{\ind_{\{u\le\zeta_i\wedge\zeta_k\}}}{1+Nd_{ik}^X(u-)}\,du.
\end{align*}
We estimate the time spent at small distances using the following concave function:
\[
h_N(x):=\int_0^2\frac{x\wedge y}{1+Ny}\,dy,\qquad
0\le h_N(x)\le\frac2N\quad(x\ge0),\qquad
-h_N''(x)=\frac1{1+Nx}\quad(0<x<2).
\]
Order the two paths at $u_0=s_i\vee s_k$ and let $D$ be their nonnegative difference, with $0\le D\le2\pi$ on $\T$. Then $D$ is a martingale with jumps bounded by $2j_N$ and $d\langle D\rangle_u=Q_N(D_{u-})\,du$. For $L\le x\le1$ and $|v|\le2j_N$, we have $x/2\le x+zv\le3x/2$ for $0\le z\le1$. Hence
\begin{align*}
h_N(x+v)-h_N(x)-vh_N'(x)=-v^2\int_0^1\frac{1-z}{1+N(x+zv)}\,dz\le-\frac{v^2}{3(1+Nx)}.
\end{align*}
For other values of $x$, concavity gives $h_N(x+v)-h_N(x)-vh_N'(x)\le0$ whenever $x,x+v\ge0$. By It\^o's formula and $Q_N\ge c$ on $[L,1]$,
\begin{align*}
\frac{c}{3}\,\E\!\left[\int_{u_0}^T\frac{\ind_{\{L\le D_{u-}\le1\}}}{1+ND_{u-}}\,du\right]\le\frac13\E\!\left[\int_{u_0}^T
\frac{Q_N(D_{u-})\ind_{\{L\le D_{u-}\le1\}}}{1+ND_{u-}}\,du\right]\le\E[h_N(D_{u_0})-h_N(D_T)]
\le\frac2N.
\end{align*}
On $\T$, $2\pi-D$ is also a nonnegative martingale, and the same estimate applies since $Q_N(2\pi-d)=Q_N(d)$. Recall that $d_{ik}^X=D$ on $\R$ and $d_{ik}^X=D\wedge(2\pi-D)$ on $\T$. By the definition of $\zeta_{\max\{i,k\}}$, we have $d_{ik}^X(u-)\ge L$ for distinct $i,k\in I(u)$. Hence
\begin{align*}
\E\!\left[\int_{u_0}^T
\frac{\ind_{\{u\le\zeta_i\wedge\zeta_k\}}}{1+Nd_{ik}^X(u-)}\,du\right]\le\E\!\left[\int_{u_0}^T
\frac{\ind_{\{L\le d_{ik}^X(u-)\le1\}}}{1+Nd_{ik}^X(u-)}\,du\right]+\frac TN\le\frac{C_T}{N}.
\end{align*}
By Doob's inequality,
\[
\E\!\left[\max_{i<m}\sup_{s_i\le u\le T}|E_i(u)|^2\right]
\le4\sum_{i<m}\E[\langle E_i\rangle_T]
\le\frac{C_{m,T}}N.
\]

By the KMT approximation estimate in the proof of Proposition~\ref{prop:brownian-approximation}, we can construct independent Brownian motions $B_i$ of variance rate $\sigma_{\mathcal A}^2$, started at $x_i$ at time $s_i$, on an extension of the original probability space. Since $j_N+|\sqrt{K_N(0)}-\sigma_{\mathcal A}|=O(N^{-1})$, for every $\varepsilon>0$ and all sufficiently large $N$,
\[
\P\!\left\{\max_{i<m}\sup_{s_i\le u\le T}|x_i+L_i(u)-B_i(u)|>C_\varepsilon N^{-1}\log N\right\}\le\varepsilon.
\]
Set
\[
e_*:=\max_{i<m}\sup_{s_i\le u\le T\wedge\zeta_i}|X_i(u)-B_i(u)|.
\]
Since $N^{-1}\log N=o(N^{-1/2})$, the preceding Brownian approximation and Markov's inequality give, for each $A>0$ and all sufficiently large $N$,
\[
\P\{e_*>2AN^{-1/2}\}
\le\P\!\left\{\max_{i<m}\sup_{s_i\le u\le T}|E_i(u)|>AN^{-1/2}\right\}+\varepsilon
\le\frac{C_{m,T}}{A^2}+\varepsilon.
\]
Using $\varepsilon/2$ in this bound and choosing $A$ so that $C_{m,T}/A^2\le\varepsilon/2$, we obtain
\begin{equation}\label{eq:finger-active}
\P\{e_*>C_\varepsilon N^{-1/2}\}\le\varepsilon.
\end{equation}

Set $\widehat W_0=B_0$ and let $\widehat W_i$ follow $B_i$ until it first meets a path $\widehat W_k$ with $k<i$ in $\Xi$, and then follow that path. To compare the paths after these times, fix $k<i$, $Z=X,\widehat W$ and $0<r\le b$. Let $\nu$ be the first $u\ge s_i$ with $d_{ik}^Z(u)\le r$. On $\{\nu\le T\}$, order the two paths at $\nu$ so that their nonnegative difference $D$ satisfies $D_\nu=d_{ik}^Z(\nu)$, choosing the shorter arc at $\nu$ on $\T$. With this choice, $D$ is a nonnegative martingale and $d_{ik}^Z(v)\le D_v$ for $v\ge\nu$. Applying Doob's inequality in the filtration of $Z$,
\begin{align*}
\P\{\exists\,s_i\le u\le v\le T:
d_{ik}^Z(u)\le r,\ d_{ik}^Z(v)>b\}\le\P\{\nu\le T,\ \sup_{\nu\le v\le T}D_v>b\}
\le\frac1b\E[\ind_{\{\nu\le T\}}D_\nu]
\le\frac rb.
\end{align*}
Set
\[
e_i:=\max_{k\le i}\sup_{s_k\le u\le T}d_\Xi(X_k(u),\widehat W_k(u)).
\]
Let $\theta_i$ be the minimum of $\zeta_i$ and the first meeting time of $\widehat W_i$ with a path of smaller index. Up to $\theta_i\wedge T$, we have $d_\Xi(X_i,\widehat W_i)\le e_*$. If $\theta_i\le T$, there is some $k<i$ with $d_{ik}^X(\theta_i)\le L$ or $d_{ik}^{\widehat W}(\theta_i)=0$. By the triangle inequality,
\[
d_{ik}^X(\theta_i)\vee d_{ik}^{\widehat W}(\theta_i)\le L+e_*+e_{i-1}.
\]
On $\{L+e_*+e_{i-1}\le r\}$, both distances are at most $r$ at $\theta_i$. For $\theta_i\le u\le T$,
\[
d_\Xi(X_i(u),\widehat W_i(u))
\le d_{ik}^X(u)+d_{ik}^{\widehat W}(u)+e_{i-1}.
\]
Since $d_\Xi(X_i(u),\widehat W_i(u))\le e_*$ up to $\theta_i\wedge T$, the preceding probability bound gives
\begin{align*}
\P\{e_i>r+2b\}
&\le\P\{L+e_*+e_{i-1}>r\}\\
&\quad+\sum_{k<i}\sum_{Z\in\{X,\widehat W\}}
\P\{\exists\,s_i\le u\le v\le T:d_{ik}^Z(u)\le r,\ d_{ik}^Z(v)>b\}\\
&\le\P\{L+e_*+e_{i-1}>r\}+\frac{2ir}{b}.
\end{align*}
Since $e_0\le e_*$, we proceed by induction. Fix $\varepsilon>0$ and take $r=AN^{-1/2}$ and $b=Kr$. By~\eqref{eq:finger-active}, the induction hypothesis and $L=c_0/N$, we can choose $A$ sufficiently large so that, for all sufficiently large $N$,
\[
\P\{L+e_*+e_{i-1}>AN^{-1/2}\}\le\frac{\varepsilon}{2}.
\]
Taking $K\ge1\vee(4i/\varepsilon)$ gives
\[
\P\{e_i>(1+2K)AN^{-1/2}\}
\le\frac{\varepsilon}{2}+\frac{2i}{K}\le\varepsilon.
\]
By induction, for every $\varepsilon>0$ and all sufficiently large $N$,
\[
\P\{e_{m-1}>C_\varepsilon N^{-1/2}\}\le\varepsilon.
\]
All bounds are uniform over the deterministic terminal points. Returning to the original time, set $W_i(s)=\widehat W_i(T-s)$. The distance between the left and right limits of the Root is at most $j_N$,  so
\[
\max_{i<m}\sup_{0\le s\le t_i}
d_\Xi(R_{s,t_i}^{\mathcal A,N}(x_i),W_i(s))
\le e_{m-1}+j_N.
\]
Since $j_N=O(N^{-1})$, the claimed bound follows. Since the law of $W$ is independent of $N$ for fixed terminal points, we can use the same $W$ for all $N$ and construct the Poisson points for each $N$ according to their conditional law given $W$.
\end{proof}
\begin{proof}[Proof of Theorem~\ref{thm:fingers}]
On the probability space of Lemma~\ref{lem:finger-root-paths}, set $Y_i(s)=(R_{s,t_i}^{\mathcal A,N}(x_i),v_{\mathcal A}s)$. By the definitions of $d_{\rm H}$ and $d_\times$,
\begin{align*}
d_{\rm H}\!\left(\overline{Y_i([0,t_i])},\mathcal B_i\right)\le\sup_{0\le s\le t_i}d_\times\!\left(Y_i(s),(W_i(s),v_{\mathcal A}s)\right)=\sup_{0\le s\le t_i}d_{\Xi_{\mathcal A}}\!\left(R_{s,t_i}^{\mathcal A,N}(x_i),W_i(s)\right).
\end{align*}
By the triangle inequality,
\begin{align*}
\max_{1\le i\le m}d_{\rm H}(\mathscr F_{t_i,x_i}^{\mathcal A,N},\mathcal B_i)\le\max_{1\le i\le m}d_{\rm H}\!\left(\mathscr F_{t_i,x_i}^{\mathcal A,N},\overline{Y_i([0,t_i])}\right)
+\max_{1\le i\le m}\sup_{0\le s\le t_i}
d_{\Xi_{\mathcal A}}\!\left(R_{s,t_i}^{\mathcal A,N}(x_i),W_i(s)\right).
\end{align*}
Applying Lemma~\ref{lem:finger-geometry} with $\varepsilon/(2m)$ and Lemma~\ref{lem:finger-root-paths} with $\varepsilon/2$, we have, for every $\varepsilon>0$ and all sufficiently large $N$,
\[
\P\!\left\{\max_{1\le i\le m}d_{\rm H}(\mathscr F_{t_i,x_i}^{\mathcal A,N},\mathcal B_i)
>C_{\varepsilon/(2m)}N^{-1}\log N+C_{\varepsilon/2}N^{-1/2}\right\}\le\varepsilon.
\]
Since $m$ is fixed and $N^{-1}\log N=o(N^{-1/2})$, the theorem follows uniformly over the terminal points.
\end{proof}

\end{document}